\documentclass[11pt]{article}
\usepackage[T1]{fontenc}
\usepackage{lmodern}
\usepackage[margin=1in]{geometry}
\usepackage{amsmath,amssymb,amsthm,booktabs,graphicx,microtype}
\usepackage{tikz,float}
\definecolor{figInk}{HTML}{142C3D}
\definecolor{figTeal}{HTML}{007C78}
\definecolor{figRust}{HTML}{A84325}
\usepackage[hidelinks]{hyperref}
\numberwithin{equation}{section}
\newtheorem{theorem}{Theorem}[section]
\newtheorem{proposition}[theorem]{Proposition}
\newtheorem{corollary}[theorem]{Corollary}
\theoremstyle{remark}

\newcommand{\C}{\mathbb C}
\renewcommand{\Re}{\operatorname{Re}}
\renewcommand{\Im}{\operatorname{Im}}
\newcommand{\dist}{\operatorname{dist}}
\newcommand{\Lcert}{\underline L}
\title{\vspace*{-1.8em}Bounds on the Distance to Zeros of the Riemann Zeta Function:\\
Theory and Certified Computation}
\author{Bahman Kalantari\\[3pt]
\small Professor Emeritus, Department of Computer Science, Rutgers University\\
\small New Brunswick, New Jersey, USA}
\date{}
\begin{document}
\maketitle
\vspace{-1.1\baselineskip}
\begin{abstract}
We apply an infinite family of bounds on zeros of analytic functions to
the Riemann zeta function through the entire function
$F(s)=(s-1)\zeta(s)$ for $s\ne1$, with $F(1)=1$. These bounds are
derived from the Basic Family of iteration functions, indexed by integers
$m\ge2$, whose first two members are Newton's and Halley's maps. Given a
point $s_0$ with $F(s_0)\ne0$, we compute a certified lower estimate
$\Lcert_m(s_0)$ of the theoretical bound $L_m(s_0)$ on the distance to
the nearest zero. We prove that $L_m(s_0)$ converges to that distance and give a finite
certificate controlling roundoff and the infinite coefficient tail.
Combining the bounds with the Riemann--von Mangoldt formula, we prove that
$m=O(\log t)$ and $O(\log t)$ Taylor coefficients suffice for any fixed
relative accuracy as $t\to\infty$ on $\Re(s)=\sigma$, $0<\sigma\le1$,
at centers where $F(s_0)\ne0$, given sufficient working precision.
At heights $10^j$, $j=1,\ldots,8$, on $\Re(s)=7/8$ and $\Re(s)=1$,
the radii for $m=512$ are within $1\%$ of independently certified
nearest-zero distances. We also determine the least index at which the
radius exceeds the horizontal distance to the critical line.
At $7/8+10^{14}i$ the radius exceeds $3/8$ at $m=16$, and $217$ is
the first index attaining one-percent accuracy. On the classical range
through height $1000$, disks, contour counts and sign changes of Hardy's
$Z$-function recover all $649$ nontrivial zeros. Disks and bounds on $F'$
also certify that each zero in the range is simple and on the critical
line. The certificates assume neither the Riemann hypothesis nor a
fixed zero-free half-plane. We give equivalent formulations of the
hypothesis using nearest-zero distances and certified disks.
\end{abstract}
\noindent\textbf{Keywords:} Riemann zeta function; bounds on zeros;
nearest-zero distance; zero-free regions; reciprocal power series;
validated numerics.

\begingroup\linespread{0.96}\selectfont
\section{Introduction}
How closely can the distance from a prescribed complex point to the nearest
zero of the Riemann zeta function be bounded without first locating that
zero?
For any point $s_0$ in the critical strip with $\zeta(s_0)\ne0$, we obtain
a family of lower bounds $L_m(s_0)$ and prove that they converge to the
distance from $s_0$ to the nearest zero of $\zeta$ as $m\to\infty$.
We show how a finite computation can certify a zero-free disk about $s_0$
whose radius is arbitrarily close to that distance.
The bounds for zeros of analytic functions were introduced by the author
in 2005 \cite{kalantari,kalantari-corr}. Even under the Riemann hypothesis
(RH), the distance from $s_0=\sigma+it$ to the nearest nontrivial zero
depends on how close $t$ is to a zero ordinate.

These bounds are derived from the Basic Family of iteration functions for
root-finding. For a variety of results on this family, see~\cite{kalantari-book}.
The original bounds apply to analytic functions \cite{kalantari,kalantari-corr}.
For polynomials, Jin \cite[Theorem~3.1]{jin} identified the reciprocal
coefficients that enter the bounds and proved convergence to the smallest
root modulus. Hohertz \cite{hohertz} gave a sufficient index for a
prescribed relative error in terms of polynomial data, including the degree.
Here we prove convergence for an entire function with a zero. Its
Taylor series can have infinitely many nonzero terms, so a finite
distance certificate must also control the coefficients beyond those
computed. Petkovi\'c~\cite{petkovic-2026} gives a historical account of
classic families of iteration functions.

The defining series for the Riemann zeta function,
$\zeta(s)=\sum_{n=1}^{\infty}n^{-s}$, converges for $\Re(s)>1$.
Analytic continuation extends the function to $\C\setminus\{1\}$,
and the identity theorem ensures that this continuation is unique
\cite[\S1.10]{dlmf}. At $s=1$ the zeta function has a simple pole of
residue $1$ \cite[\S25.2(i)]{dlmf}. Thus near $1$ we may write
$\zeta(s)=1/(s-1)+g(s)$ with $g$ analytic.

We remove the pole by setting
\begin{equation}\label{eq:F}
 F(s)=(s-1)\zeta(s),\qquad F(1)=1.
\end{equation}
Near $1$ this gives $F(s)=1+(s-1)g(s)$. Hence $F$ is entire and has
exactly the zeros of $\zeta$. At a point $s_0$ where $F(s_0)\ne0$, the
bounds $L_m(s_0)$ are strictly smaller than the distance to the nearest
zero and converge to that distance as $m\to\infty$. For a polynomial,
each $L_m$ depends on only finitely many residual coefficients. For $F$,
we use Taylor coefficients at $s_0$ to enclose the residual coefficients
through a chosen degree.
A bound on $|F|$ on a surrounding circle lets us apply Cauchy's estimate
to all remaining degrees at once. The resulting radius
$\Lcert_m(s_0)\le L_m(s_0)$ certifies that the closed disk
$|s-s_0|\le\Lcert_m(s_0)$ contains no zero of $\zeta$.

We use two methods to compute the Taylor coefficients $F_j=F^{(j)}(s_0)/j!$.
For the original two-line fixed-index experiments through height $10^6$, direct power-series
arithmetic gives the whole block $F_0,\ldots,F_N$ in one evaluation of
$F(s_0+w)$. At heights $10^7$ and $10^8$, we instead evaluate $F$ at
individual points on a circle and recover the coefficients from weighted
averages. This avoids a high-order power-series evaluation at these
heights. One set of point values supplies all the coefficients and
can also be used in the consecutive-index searches. The two methods also provide a
check on each other. At height $10^4$ the two enclosures overlapped
for each of the first 64 normalized coefficients of positive degree. The radius of the sampling circle affects numerical
accuracy, as discussed by Bornemann \cite{bornemann}.

Our choice of centers is motivated by two OpenAI preprints. The first
reports that $\zeta$ has no zeros in $\Re(s)>7/8$ \cite{openai}, and the
second gives a separate proof for $\Re(s)>11/12$ \cite{openai-eleven}.
We therefore take $s_0=\sigma+it$ on the two boundary lines,
$\sigma=7/8$ and $\sigma=11/12$. Their horizontal distances to the
critical line $\Re(s)=1/2$ are $3/8$ and $5/12$, respectively.
A disk centered at $s_0$ crosses the critical line when its radius
exceeds $\sigma-1/2$. The computation assumes neither reported half-plane.

For comparison we also use the classical zero-free line $\Re(s)=1$.
Hadamard and de la Vall\'ee Poussin independently proved in 1896 that
$\zeta(1+it)\ne0$ for $t\ne0$ \cite[\S25.10(i)]{dlmf}.
Together with $F(1)=1$, this gives $F\ne0$ on the entire line.
Our bounds quantify the radius of a zero-free disk at each tested point
on it.

How many Taylor coefficients suffice as the height increases?
Proposition~\ref{prop:logarithmic} shows that, on a fixed line
$0<\sigma\le1$, a relative error $\varepsilon$ in the radius can be
attained with $m,N=O_\varepsilon(\log t)$ at nonzero centers
$s_0=\sigma+it$, for all sufficiently large $t$ and sufficient working
precision. The Riemann--von Mangoldt formula controls the number of
nearby zeros. This yields bounds on both the Basic Family index $m$ and the
last Taylor degree $N$. The cost of evaluating those coefficients and
the precision needed when $s_0$ is close to a zero are separate questions.
In the experiments a separate enclosure of the nearest-zero distance
lets us check the relative error at each individual center.

A disk centered at $\sigma+it_0$ also excludes zeros at nearby heights.
If it reaches beyond the critical line, its intersection with the line
gives a zero-free interval of ordinates. On the boundary of a known
zero-free half-plane it also quantifies a local extension to the left.

At the selected points we measure the accuracy
of the bounds and the cost of certifying them. For the distance experiments,
zero isolation and counting supply independent reference distances. In
Section~\ref{sec:window-timing} we use the disks to exclude zeros from
parts of the critical strip. Contour counts in the remaining cells supply
the completeness check in our demonstration through height $1000$.
A second verification on the same range uses the disks and enclosures of
$F'$ to prove simplicity and critical-line location without counting zeros.
Platt and Trudgian \cite{platt-trudgian} used a variant of Turing's method
to establish completeness through height $3\,000\,175\,332\,800$.
Hiary, Ireland, and Kyi \cite{hiary}
give another approach to verification for zeta and other $L$-functions.
Whenever a certified zero-free disk crosses the critical line, its intersection
with that line gives an interval of heights that can be skipped in a search
for critical-line zeros. Once a simple zero has been located, applying the
same bounds after removing its factor gives a lower bound on its distance
to the nearest distinct zero.

Section~\ref{sec:basic-family-distance} derives the distance bounds from
the Basic Family expansion at a zero and gives $L_2$ and $L_3$.
Section~\ref{sec:theory} uses reciprocal series to prove convergence,
describes the computation for a fixed $m$, and treats the separation
of a simple zero from the other zeros. Section~\ref{sec:certification}
develops the finite certificate for $\zeta$ and proves the logarithmic
bounds on the index and Taylor cutoff. Section~\ref{sec:rh} relates
the distance thresholds to RH, transfers certificates to nearby heights,
and studies uniform and height-dependent refinements of zero-free
half-planes. Sections~\ref{sec:experiments} and~\ref{sec:cost} report
the first indices for the horizontal-distance and relative-accuracy
targets, discuss computational costs, and apply the disks, contour counts, and derivative test to verification over height intervals.

\par\endgroup
\section{The Basic Family and the distance to the nearest zero}
\label{sec:basic-family-distance}

Let $f$ be analytic near $z$ and write $a_j=f^{(j)}(z)/j!$ for $j\ge0$,
so $a_0=f(z)$. We write $a_j(z)$ when the center needs to be explicit. Set $D_0(z)=1$. For $m\ge1$ and $k\ge m+1$, define the
two $m\times m$ determinants
\begingroup
\setlength{\arraycolsep}{3pt}
\[
 D_m(z)=
 \begin{vmatrix}
 a_1 & a_2 & a_3 & \cdots & a_{m-1} & a_m \\
 a_0 & a_1 & a_2 & \cdots & a_{m-2} & a_{m-1} \\
 0 & a_0 & a_1 & \ddots & \vdots & \vdots \\
 \vdots & \ddots & \ddots & \ddots & a_2 & a_3 \\
 0 & \cdots & 0 & a_0 & a_1 & a_2 \\
 0 & \cdots & 0 & 0 & a_0 & a_1
 \end{vmatrix},
 \qquad
 \widehat D_{m,k}(z)=
 \begin{vmatrix}
 a_2 & a_3 & a_4 & \cdots & a_m & a_k \\
 a_1 & a_2 & a_3 & \cdots & a_{m-1} & a_{k-1} \\
 a_0 & a_1 & a_2 & \ddots & \vdots & a_{k-2} \\
 \vdots & \ddots & \ddots & \ddots & a_3 & \vdots \\
 0 & \cdots & \ddots & a_1 & a_2 & a_{k-m+2} \\
 0 & \cdots & 0 & a_0 & a_1 & a_{k-m+1}
 \end{vmatrix}.
\]
\endgroup
With $a_j=0$ for $j<0$, the $(i,j)$ entry of the first matrix is $a_{j-i+1}$.
Thus every entry on its main diagonal is $a_1=f'(z)$, and every entry on
its first subdiagonal is $a_0=f(z)$. In the second matrix the entry is
$a_{j-i+2}$ for $1\le j<m$ and $a_{k-i+1}$ for $j=m$.
For $m=1$, the determinants reduce to $D_1(z)=a_1$ and $\widehat D_{1,k}(z)=a_k$.
The \emph{Basic Family} \cite{kalantari,kalantari-corr,kalantari-book} consists of the iteration functions
\[
 B_m(z)=z-f(z)\frac{D_{m-2}(z)}{D_{m-1}(z)},\qquad m\ge2,\quad D_{m-1}(z)\ne0.
\]
Its first two members are Newton's map $B_2$ and Halley's map $B_3$.

\smallskip\noindent
\textbf{Expansion at a zero.}
Let $m\ge2$ and $D_{m-1}(z)\ne0$. Suppose $\theta$ is a zero of $f$
in the open disk of convergence of its Taylor series about $z$.
The Basic Family expansion at a zero of any multiplicity
\cite{kalantari,kalantari-corr} (see also \cite[Chap.~15, pp.~339--342]{kalantari-book})
gives
\begin{equation}
 B_m(z)=\theta+(-1)^m\sum_{k=m}^{\infty}
       \frac{\widehat D_{m-1,k}(z)}{D_{m-1}(z)}(\theta-z)^k .
 \label{eq:bf-root-expansion}
\end{equation}
Formula \eqref{eq:bf-root-expansion} expresses the error $B_m(z)-\theta$
after one step in powers of $\theta-z$, beginning with degree $m$.
All the determinants in its coefficients are evaluated at $z$.
We now use this expansion to bound the distance from a prescribed
point $s_0$ to the nearest zero of $f$.

\smallskip\noindent
\textbf{Distance from a prescribed point.}
Suppose $f$ is entire with at least one zero and $f(s_0)\ne0$.
Set $d(s_0)=\min_{f(\theta)=0}|\theta-s_0|$ and $g(u)=(u-s_0)f(u)$.
Then $g$ has a simple zero at $s_0$ and also vanishes at each zero $\theta$
of $f$. Use superscript $g$ for its Basic Family and determinants. Since
$B_m^g(s_0)=s_0$ and $D_{m-1}^g(s_0)=f(s_0)^{m-1}$,
applying \eqref{eq:bf-root-expansion} to $g$ at $z=s_0$, subtracting
$\theta$, and dividing by $\theta-s_0\ne0$ gives
\begin{equation}\label{eq:Q-determinant}
 1=(-1)^{m+1}\sum_{\ell=m-1}^\infty Q_{m,\ell}(s_0)(\theta-s_0)^\ell,
 \qquad
 Q_{m,\ell}(s_0)=\frac{\widehat D^g_{m-1,\ell+1}(s_0)}{f(s_0)^{m-1}}.
\end{equation}
These determinants use only derivatives of $f$ at $s_0$, since $g^{(j+1)}(s_0)/(j+1)!=f^{(j)}(s_0)/j!$ for $j\ge0$.
Let $r_m$ be the unique number in $(0,1)$ satisfying
\begin{equation}\label{eq:rm}
 r_m^{m-1}+r_m=1.
\end{equation}
Then
\begin{equation}
 L_m(s_0)=\frac{r_m}{\Gamma_m(s_0)}\le d(s_0),\qquad
 \Gamma_m(s_0)=\sup_{\ell\ge m-1}|Q_{m,\ell}(s_0)|^{1/\ell}.
 \label{eq:bf-zero-distance}
\end{equation}
Indeed, if $v=\Gamma_m(s_0)|\theta-s_0|<r_m$, the absolute sum is at most
$v^{m-1}/(1-v)<1$.

The first two bounds follow directly from \eqref{eq:Q-determinant} and
\eqref{eq:bf-zero-distance}. Writing $a_j=f^{(j)}(s_0)/j!$, we obtain
\[
 L_2(s_0)=\frac{1/2}{\displaystyle\sup_{\ell\ge1}
       \left|\frac{a_\ell}{a_0}\right|^{1/\ell}},\qquad
 L_3(s_0)=\frac{(\sqrt5-1)/2}{\displaystyle\sup_{\ell\ge2}
       \left|\frac{a_0a_\ell-a_1a_{\ell-1}}{a_0^2}\right|^{1/\ell}}.
\]
For a polynomial $p$ of degree $n$, these lower bounds also give upper
bounds on the moduli of its roots. Its reciprocal polynomial
$q(w)=w^n p(1/w)$ has $q(0)$ equal to the leading coefficient of $p$.
Each nonzero root $\alpha$ of $p$ gives a root $1/\alpha$ of $q$.
Thus, if the Basic Family bound at the origin certifies that $q$ has no
zero in $|w|<L$, with $L>0$, then $|\alpha|\le 1/L$ for every root
of $p$. A root at the origin satisfies the same inequality.

McNamee and Olhovsky \cite{mcnamee-olhovsky} tested 45 upper bounds for
the largest root modulus on a sample of 1,200 polynomials. On average,
the upper bound from the Basic Family overestimated this modulus by a
smaller factor than any of the other 44 bounds.

Section~\ref{sec:theory} identifies $(-1)^{m-2}Q_{m,\ell}$
with the reciprocal-series coefficient $c_{m-2,\ell}$ and proves that
$L_m(s_0)<d(s_0)$ for each finite $m$ and $L_m(s_0)\to d(s_0)$.

\section{Reciprocal series and convergence of the distance bounds}\label{sec:theory}
Fix $s_0$ as in Section~\ref{sec:basic-family-distance} and write
$d=d(s_0)>0$. The minimum is attained because the zero set of $f$ is
nonempty and closed. At this center let $a_j=a_j(s_0)=f^{(j)}(s_0)/j!$.
Normalizing by $a_0=f(s_0)\ne0$ gives
\begin{equation}\label{eq:normalized}
 A(w)=\frac{f(s_0+w)}{f(s_0)}=\sum_{j=0}^{\infty}\alpha_j w^j,
 \qquad \alpha_j=\frac{a_j}{a_0},\qquad \alpha_0=1.
\end{equation}
The reciprocal is analytic for $|w|<d$, and its coefficients satisfy
\begin{equation}\label{eq:reciprocal}
 \frac1{A(w)}=\sum_{j=0}^{\infty}b_jw^j,\qquad
 b_0=1,\qquad b_j=-\sum_{i=1}^{j}\alpha_i b_{j-i}\quad(j\ge1).
\end{equation}
Expanding $D_j(s_0)$ along its first row gives this same recurrence for
$(-1)^jD_j(s_0)/a_0^j$, with the same initial value. Hence
\begin{equation}\label{eq:reciprocal-D}
 b_j=(-1)^j\frac{D_j(s_0)}{a_0^j},\qquad j\ge0.
\end{equation}

For $m\ge2$, truncate the reciprocal series at degree $K=m-2$.
Multiplication by $A$ cancels the terms of degrees $1,\ldots,K$, giving
\begin{equation}\label{eq:residual}
 \begin{aligned}
 P_K(w)&=\sum_{j=0}^{K}b_j w^j,\qquad
 E_K(w)=A(w)P_K(w)-1=\sum_{\ell=K+1}^{\infty}c_{K,\ell}w^\ell,\\
 c_{K,\ell}&=\sum_{j=0}^{K} b_j\alpha_{\ell-j}\qquad(\ell\ge K+1).
 \end{aligned}
\end{equation}
Jin's truncation index $k$ in the polynomial case \cite{jin} corresponds to
$K=m-2$ here.

These residual coefficients are precisely the signed determinants in
\eqref{eq:Q-determinant}. Indeed, for $g(u)=(u-s_0)f(u)$ the Taylor
coefficients at $s_0$ satisfy $g(s_0)=0$ and
$g^{(j+1)}(s_0)/(j+1)!=a_j$. After dividing each row of the matrix for
$\widehat D^{\,g}_{K+1,\ell+1}(s_0)$ by $a_0$, its subdiagonal in
the first $K$ columns consists of ones and its last column is
$(\alpha_\ell,\ldots,\alpha_{\ell-K})^T$. The minor obtained by
deleting this column and row $j+1$ equals $D_j(s_0)/a_0^j$ for
$0\le j\le K$. Expansion along the last column and
\eqref{eq:reciprocal-D} therefore give
\begin{equation}\label{eq:residual-determinant}
 c_{K,\ell}=(-1)^K\frac{\widehat D^{\,g}_{K+1,\ell+1}(s_0)}
                            {a_0^{K+1}}
           =(-1)^K Q_{m,\ell}(s_0),\qquad \ell\ge K+1.
\end{equation}
Thus the bound in \eqref{eq:bf-zero-distance} can be evaluated as
\begin{equation}\label{eq:bound}
 \Gamma_m=\sup_{\ell\ge m-1}|c_{m-2,\ell}|^{1/\ell},
 \qquad L_m=\frac{r_m}{\Gamma_m}.
\end{equation}
The constants in \eqref{eq:rm} satisfy $r_m\uparrow1$. Indeed,
$x^{m-1}+x-1$ is strictly increasing for $x\ge0$ and changes sign
between $0$ and $1$. Substituting $r_m$ in $x^m+x-1$ gives a negative
value, so $r_{m+1}>r_m$. A limit below $1$ would force
$r_m^{m-1}=1-r_m$ to tend both to zero and to a positive number.
For a polynomial $A$ of degree $n$, Jin's residual $AP_K-1$ has degree
at most $n+K$. Jin controls the coefficients of $1/A$ using its
partial fractions at the finitely many polynomial roots
\cite[proof of Theorem~3.1]{jin}. Hohertz bounds these coefficients
using the degree and the nearest-root modulus \cite{hohertz}.
For an entire $A$, there need be no last residual degree. We instead
apply Cauchy's estimate to both $A$ and $1/A$ on each circle
$|w|=R_*<d$. This bounds every residual coefficient by the same
geometric estimate and gives \eqref{eq:order}. For a fixed index,
Section~\ref{sec:tail} uses a separate outer circle to certify the
omitted tail in a finite computation.

\begin{theorem}[Exclusion, strictness, and convergence]\label{thm:main}
Let $f$ be entire with at least one zero, and suppose $f(s_0)\ne0$.
For each $m\ge2$, the supremum in \eqref{eq:bound} is a positive finite
maximum. Thus some integer $\ell_*\ge m-1$ satisfies
$\Gamma_m=|c_{m-2,\ell_*}|^{1/\ell_*}$. The bounds satisfy
\begin{equation}\label{eq:strict}
 0<L_m<d,\qquad \lim_{m\to\infty}L_m=d.
\end{equation}
More quantitatively, if $0<R_*<d$ and
\begin{equation}\label{eq:H}
 H\ge \frac{\max_{|w|=R_*}|A(w)|}{\min_{|w|=R_*}|A(w)|},
\end{equation}
then
\begin{equation}\label{eq:order}
 L_m\ge\frac{R_*r_m}{((m-1)H)^{1/(m-1)}}.
\end{equation}
\end{theorem}
\begin{proof}
Fix $m$ and put $K=m-2$. At a zero of $A$ the residual $AP_K-1$ equals
$-1$, so at least one coefficient root $|c_{K,\ell_0}|^{1/\ell_0}$ is
positive. Since the residual is entire, its coefficient roots tend to
zero. Only finitely many are at least as large as this positive term, and
the largest of those is $\Gamma_m$.

By \eqref{eq:bf-zero-distance} and \eqref{eq:residual-determinant},
$L_m\le d$. To see that the inequality is strict, let $w_*$ be a
displacement to a nearest zero. At $w_*$, \eqref{eq:residual} gives
$1\le\sum_{\ell\ge m-1}|c_{K,\ell}|d^\ell$.
Equality $L_m=d$ would imply $\Gamma_m d=r_m$. For all sufficiently large $\ell$,
$|c_{K,\ell}|^{1/\ell}<\Gamma_m$, so in that case
\[
 1\le\sum_{\ell\ge m-1}|c_{K,\ell}|d^\ell
 <\sum_{\ell\ge m-1}r_m^\ell
 =\frac{r_m^{m-1}}{1-r_m}=1.
\]
This proves strictness.

For the quantitative bound, write
$\mathcal M=\max_{|w|=R_*}|A(w)|$ and
$\mathcal B=\max_{|w|=R_*}|1/A(w)|$.
To bound their coefficients, we use Cauchy's integral formula. If $g$
is analytic on a neighborhood of the closed disk $|w|\le R_*$, its
coefficient of $w^j$, denoted by $[w^j]g(w)$, is
\begin{equation}\label{eq:cauchy}
 [w^j]g(w)=\frac1{2\pi i}\int_{|w|=R_*}
                  \frac{g(w)}{w^{j+1}}\,dw.
\end{equation}
On the circle, $|w^{j+1}|=R_*^{j+1}$ and the path has length
$2\pi R_*$. Taking absolute values in \eqref{eq:cauchy} therefore gives
\[
 \bigl|[w^j]g(w)\bigr|
 \le \frac{2\pi R_*}{2\pi R_*^{j+1}}\max_{|w|=R_*}|g(w)|
 =\frac{\max_{|w|=R_*}|g(w)|}{R_*^j}.
\]
This inequality is Cauchy's coefficient estimate. Applying it first to
$A$ and then to $1/A$ gives $|\alpha_j|\le\mathcal M R_*^{-j}$ and
$|b_j|\le\mathcal B R_*^{-j}$. Here $R_*<d$ ensures that $1/A$ is
analytic throughout the closed disk.
There are $K+1=m-1$ terms in $c_{K,\ell}$, whence
\[
 |c_{K,\ell}|\le(m-1)\mathcal M\mathcal B R_*^{-\ell}
 \le(m-1)H R_*^{-\ell}.
\]
Since $(m-1)H\ge1$ and $\ell\ge m-1$, taking coefficient roots
and their supremum proves \eqref{eq:order}.
For fixed $R_*<d$ its right side tends to $R_*$.
It follows that $\liminf_m L_m\ge R_*$ for every $R_*<d$.
Together with $L_m<d$, this proves convergence.
\end{proof}

\begin{corollary}[A sufficient index]\label{cor:order}
If $0<a<R_*<d$ and $H$ satisfies \eqref{eq:H}, any index $m$
for which the right side of \eqref{eq:order} exceeds $a$ satisfies
$L_m>a$. Such indices exist.
\end{corollary}

The corollary turns prior information about a zero-free disk into a
sufficient index for a specified radius $a$. For the numerical results
below we instead start with a chosen $m$ and obtain a radius directly
from the coefficients at the center.

\medskip\noindent
\textbf{Computing the bound at a given center.}
We give an overview of the computation here.
Section~\ref{sec:certification} gives the formulas and their justification.
Fix a center $s_0$ with $F(s_0)\ne0$, an index $m\ge2$, and an absolute
tolerance $\tau>0$. Our aim is to certify a zero-free disk about $s_0$
whose radius is within $\tau$ of $L_m(s_0)$.

Section~\ref{sec:evaluation} explains how to evaluate the continued zeta
function and hence $F$ on the selected lines.
Section~\ref{sec:tail} shows how to obtain a finite certificate from the
infinite sequence of residual coefficients. Put $K=m-2$ and choose a
trial cutoff $N\ge m-1$. We enclose the coefficients $c_{K,\ell}$
of $AP_K-1$ individually for $m-1\le\ell\le N$. For all $\ell>N$,
a single tail estimate $T_+$ bounds $|c_{K,\ell}|^{1/\ell}$.
Once at least one retained coefficient is certified nonzero, this tail
estimate, an enclosure of the largest $|c_{K,\ell}|^{1/\ell}$ in the
finite list, and a bisection bracket for $r_m$ give an interval
$[\Lcert_m,\overline L_m]$ containing $L_m(s_0)$.
We round the lower endpoint down and the upper endpoint up.

The next two subsections supply the inputs to this calculation.
Section~\ref{sec:disk-modulus} uses the Euler--Maclaurin formula with
$q$ correction terms to bound $|F(s)|$ on a circle $|s-s_0|=R$.
Cauchy's inequality then gives the tail estimate.
Section~\ref{sec:coefficients} encloses the Taylor coefficients
$F_j=F^{(j)}(s_0)/j!$ of $F(s_0+w)$ for $0\le j\le N$.
We use Acb, the complex interval arithmetic software in FLINT~\cite{flint},
either to evaluate $F(s_0+w)$ as a truncated power series or to recover
its coefficients from weighted averages of $F$ at $J>N$ equally spaced
points on a circle of radius $0<r<R$. Once the enclosure of $F_0$
excludes zero, the normalized coefficients $\alpha_j=F_j/F_0$ give
the reciprocal polynomial $P_K$ and the finite list of residual coefficients.

If $\overline L_m-\Lcert_m\le\tau$, we return $\Lcert_m$ as the certified
radius. Otherwise we keep $s_0$, $m$, and $\tau$ fixed. If the tail
estimate is too large to give the requested accuracy, we increase $N$
and, if necessary, enlarge $R$ and recompute the outer-circle bound.
On the sampling route we keep $J>N$. If the tail is already below the
certified finite maximum, we tighten the numerical enclosures. After
either refinement we recompute the endpoints and repeat the width test.
Section~\ref{sec:logarithmic} then asks how large $m$
and $N$ must be to obtain a prescribed relative accuracy in the
nearest-zero distance itself.

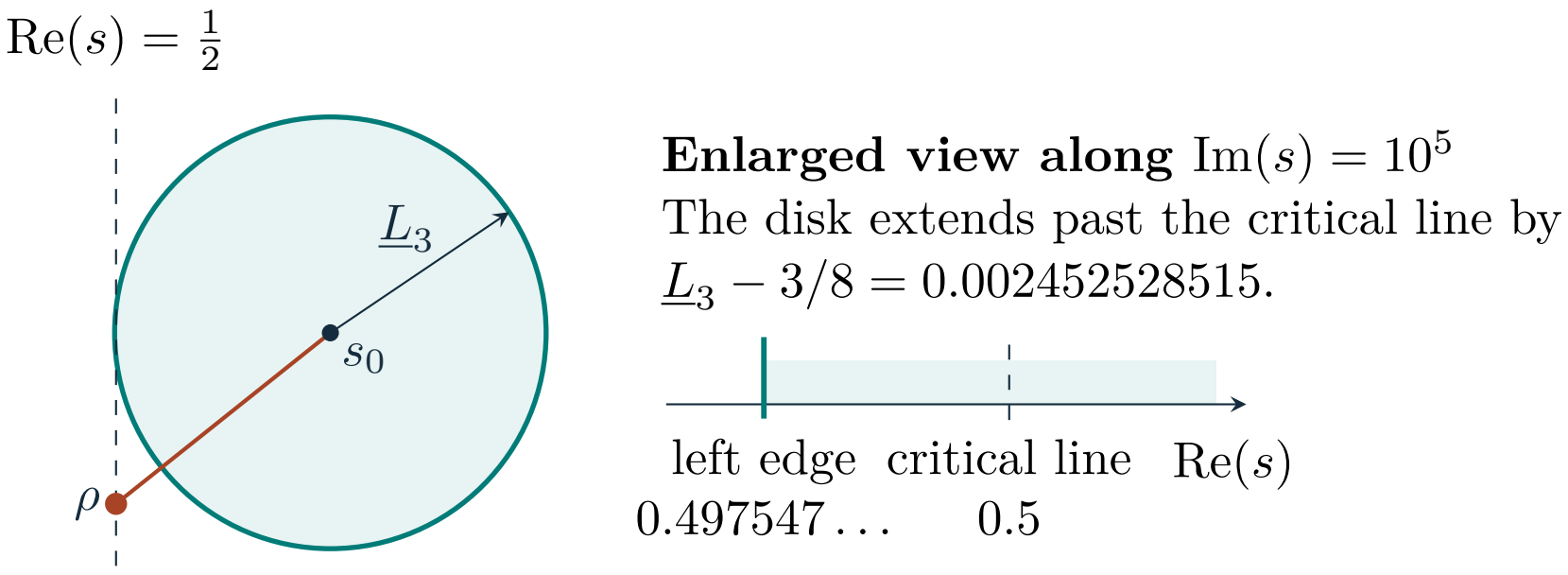
\begin{figure}[!htb]
\centering
\begin{tikzpicture}[font=\small,>=stealth]
  % The left plot has equal horizontal and vertical scales, 4 cm per unit.
  \fill[figTeal!9] (0,0) circle (1.50981011406);
  \draw[figTeal,line width=1pt] (0,0) circle (1.50981011406);
  \draw[figInk,dashed] (-1.5,-1.63) -- (-1.5,1.70);
  \node[anchor=south] at (-1.50,1.70) {$\Re(s)=\tfrac12$};
  \draw[figInk,->] (0,0) -- (34:1.50981011406)
        node[pos=.62,above left,inner sep=1pt] {$\Lcert_3$};
  \draw[figRust,line width=.8pt] (0,0) -- (-1.50,-1.19620564725);
  \fill[figInk] (0,0) circle (1.7pt) node[below right,inner sep=2pt] {$s_0$};
  \fill[figRust] (-1.50,-1.19620564725) circle (2.2pt)
      node[anchor=east,text=figInk,inner sep=3pt] {$\rho$};
  \node[anchor=west] at (2.18,1.23) {\textbf{Enlarged view along $\Im(s)=10^5$}};
  \node[anchor=west] at (2.18,.78) {The disk extends past the critical line by};
  \node[anchor=west] at (2.18,.34) {$\Lcert_3-3/8=0.002452528515$.};
  % The inset is a separate horizontal real-part scale, 700 cm per unit.
  \fill[figTeal!9] (3.03387,-.50) rectangle (6.20,-.19);
  \draw[figInk,->] (2.35,-.50)--(6.41,-.50);
  \draw[figTeal,line width=1.1pt] (3.03387,-.60)--(3.03387,-.03);
  \draw[figInk,dashed] (4.75064,-.61)--(4.75064,-.03);
  \node[below,align=center] at (3.03387,-.61) {left edge\\$0.497547\ldots$};
  \node[below,align=center] at (4.75064,-.61) {critical line\\$0.5$};
  \node[below] at (6.32,-.61) {$\Re(s)$};
\end{tikzpicture}
\caption{The certified disk of radius $\Lcert_3=0.377452528515$ about
$s_0=7/8+10^5i$. The nearest zero $\rho$, at ordinate
$99999.700948588\ldots$, lies at distance $d(s_0)\approx0.4796423114$.
Its position comes from
the independent reference computation in Section~\ref{sec:accuracy}.
The detail at right magnifies the interval between the left edge of
the disk and the critical line.}
\label{fig:worked-disk}
\end{figure}

\medskip\noindent
\textit{Worked example with $m=3$.}
At $s_0=7/8+10^5 i$ we have $K=1$, $P_1(w)=1-\alpha_1w$, and
$c_{1,\ell}=\alpha_\ell-\alpha_1\alpha_{\ell-1}$ for $\ell\ge2$.
Choose $R=4$, for which $q=2$ suffices, and request $\tau=10^{-12}$.
The estimate in Section~\ref{sec:tail} gives $C_{1,4}<1.32\times10^{22}$,
where $|c_{1,\ell}|\le C_{1,4}/4^\ell$. With $N=16$ this estimate
gives the rounded tail bound $T_+=5.003$. With this bound the lower
endpoint can be at most $r_3/5.003<0.124$.
With $N=32$ the same estimate gives $T_+=1.171$. Now the 31 coefficient
roots of degrees $2$ through $32$ have a maximum between $1.63738203$
and $1.63738204$, so every omitted degree is smaller. Using the
full-precision finite endpoints and $r_3=(\sqrt5-1)/2$ gives
\[
 \Lcert_3=0.377452528515\ \le\ L_3(s_0)\ \le\ 0.377452528516 .
\]
The width is $10^{-12}$ and the certified radius exceeds $3/8$
(Figure~\ref{fig:worked-disk}). The upper endpoint for $m=2$ was
$0.255149485558<3/8$, so $m=3$ is the first successful index.
The original threshold search used $N=256$ because it prepared a single
coefficient block for indices through $m=64$. The smaller cutoff above
suffices for $m=3$ alone.

\begin{proposition}[Continuity in the center]\label{prop:continuity}
For fixed $m$, $L_m(s_0)$ is continuous on $\{s_0:f(s_0)\ne0\}$.
\end{proposition}
\begin{proof}
On a compact neighborhood of a nonzero center, the normalized
coefficients, reciprocal coefficients, and residual coefficients
are continuous. For any $R>0$, the residuals are uniformly bounded
on $|w|=R$ over these centers. Cauchy's estimate bounds their
coefficient roots by $C_R^{1/\ell}/R$, for a constant $C_R>0$.
Since $R$ can be arbitrarily large, the coefficient roots tend to
zero uniformly. Their supremum is therefore a uniform limit of
finite maxima of continuous functions. It is positive by
Theorem~\ref{thm:main}; division by it proves the claim.
\end{proof}

\medskip\noindent
\textbf{Distance from a simple zeta zero to the nearest distinct zero.}
Suppose the center $\rho$ is itself a simple zero of $\zeta$.
To measure its separation from the other zeros, remove this one factor
from the entire function $F$ of \eqref{eq:F}. Define
\[
 G_\rho(s)=\frac{F(s)}{s-\rho}\quad(s\ne\rho),\qquad
 G_\rho(\rho)=F'(\rho)=(\rho-1)\zeta'(\rho)\ne0.
\]
The removable value makes $G_\rho$ entire, and its zeros are precisely
the zeta zeros distinct from $\rho$. Theorem~\ref{thm:main}, applied to
$G_\rho$ at $\rho$, gives
\[
 0<L_m^{G_\rho}(\rho)<d_{\rm sep}(\rho),\qquad
 L_m^{G_\rho}(\rho)\longrightarrow d_{\rm sep}(\rho)
 :=\min_{\substack{\zeta(\theta)=0\\\theta\ne\rho}}|\theta-\rho|.
\]
Dividing the Taylor series of $F(\rho+w)$ by $w$ gives the normalized
Taylor coefficients of the normalized function directly,
\[
 \frac{G_\rho(\rho+w)}{G_\rho(\rho)}
 =\sum_{j=0}^\infty
   \frac{F^{(j+1)}(\rho)}{(j+1)!\,F'(\rho)}w^j.
\]
If $|F(s)|\le M$ on $|s-\rho|=R$, then $|G_\rho(s)|\le M/R$ on
that circle, which supplies the modulus bound for the residual tail.
For a numerical certificate at an isolated zero given by an enclosure,
one must carry the uncertainty in $\rho$ through these estimates and
certify that the enclosure of $F'(\rho)$ excludes zero. The resulting
disk about $\rho$ contains exactly this one zero.

\section{Finite certification for the zeta function}\label{sec:certification}
How can a finite calculation give a guaranteed zero-free radius when
the definition of $L_m$ involves infinitely many coefficients? We work
with $F$ from \eqref{eq:F} at centers $s_0=\sigma+it$, $t>0$. We take
$\sigma=7/8$ and $11/12$ for the two interior lines and $\sigma=1$
for comparison on the classical zero-free line. Section~\ref{sec:evaluation} explains how
to evaluate the zeta function on these lines. Section~\ref{sec:tail}
combines the coefficients we compute with a bound for all higher
coefficients. The next two subsections supply its inputs.
Section~\ref{sec:disk-modulus} bounds $|F|$ on a disk, and
Section~\ref{sec:coefficients} computes the Taylor coefficients
through a chosen degree with rigorous error bounds.

The unnormalized Taylor coefficients $F_j=F^{(j)}(s_0)/j!$ are
\begin{align}
 F_0&=(s_0-1)\zeta(s_0),\notag\\
 F_j&=(s_0-1)\frac{\zeta^{(j)}(s_0)}{j!}
       +\frac{\zeta^{(j-1)}(s_0)}{(j-1)!},\qquad j\ge1.
 \label{eq:Fj}
\end{align}
A complex enclosure of $F_0$ that excludes zero permits division by
$F_0$ in the normalization $\alpha_j=F_j/F_0$.

\subsection{Evaluating zeta on the chosen vertical lines}\label{sec:evaluation}
The Dirichlet series for $\zeta$ converges absolutely on $\Re(s)>1$.
For $0<\Re(s)<1$ an elementary continuation is \cite[Eq.~25.2.3]{dlmf}
\begin{equation}\label{eq:eta-evaluation}
 \zeta(s)=\frac{\eta(s)}{1-2^{1-s}},\qquad
 \eta(s)=\sum_{n=1}^\infty(-1)^{n-1}n^{-s}.
\end{equation}
The identity follows by separating even terms where the original
series converges absolutely and then by analytic continuation. The
denominator is nonzero in the open strip.

For the computations we use the Arb/Acb routines for $\zeta$ at a
complex point or with a power-series argument. These routines return
enclosures that include the evaluation error \cite{flint,johansson-zeta}.
For the direct-series runs, \texttt{acb\_series.zeta(deflate=True)}
returns the pole-subtracted zeta series. Multiplication by $s-1$ and
addition of $1$ recover the series for $F$. For the Fourier runs,
including the large-height test at $10^{14}$, the program calls
\texttt{acb.zeta()} at each sample point and multiplies by $s-1$.
The underlying evaluation algorithm is selected by FLINT.
Our code separately evaluates an Euler--Maclaurin bound for the
maximum of $|F|$ on a disk. That bound, derived in
Section~\ref{sec:disk-modulus}, is the input $M_R^{\rm raw}$ used in the
coefficient certificates.

\subsection{Bounding the residual tail}\label{sec:tail}
To bound the omitted residual coefficients, suppose $|A(w)|\le M_R$ on
$|w|=R$, where $A(w)=F(s_0+w)/F(s_0)$. For $K=m-2$ and a cutoff
$N\ge K+1$, set

\begin{equation}\label{eq:tail}
 C_{K,R}=M_R\sum_{j=0}^K|b_j|R^j,\qquad
 T_{K,N,R}=\frac1R\max\{1,C_{K,R}^{1/(N+1)}\}.
\end{equation}
The coefficient of positive degree $\ell$ in $AP_K-1$ equals
that in $AP_K$. Cauchy's estimate applied to the latter product
therefore gives $|c_{K,\ell}|\le C_{K,R}R^{-\ell}$. Consequently
\begin{equation}\label{eq:tail-certificate}
 |c_{K,\ell}|^{1/\ell}\le T_{K,N,R}\quad(\ell>N).
\end{equation}
This use of Cauchy's estimate is valid for any $R>0$ because $A P_K$
is entire. In particular the estimating circle may enclose zeros of $F$.

Suppose that for some constants $g_-$ and $g_+$ we have
\[
 0<g_-\;\le\;\max_{K+1\le\ell\le N}|c_{K,\ell}|^{1/\ell}
       \;\le\; g_+.
\]
Suppose also that $T_{K,N,R}\le T_+$ and $0<r_-\le r_m\le r_+$.
Rounding lower endpoints down and upper endpoints up gives

\begin{equation}\label{eq:computable}
 \Lcert_m\le\frac{r_-}{\max\{g_+,T_+\}}
 \le L_m\le\frac{r_+}{g_-}\le\overline L_m.
\end{equation}
If $T_+<g_-$, the finite maximum controls both endpoints. This test
passed in every reported case. With $R$ fixed, increasing $N$ drives
$T_{K,N,R}$ toward $1/R$. Once a positive $g_-$ is known, choosing
$R>1/g_-$ therefore allows a sufficiently large $N$ to bring this
tail estimate below $g_-$.

For fixed $m$, these certificates can be refined arbitrarily close
to $L_m$. Indeed, choose $R>1/\Gamma_m$. Then
$T_{K,N,R}\to1/R<\Gamma_m$ as $N\to\infty$.
The finite coefficient block eventually contains a maximizing index;
increasing precision then gives $g_+\to\Gamma_m$ and $r_-\to r_m$.
For a computable center with $F(s_0)\ne0$, the required coefficients
and finite growth bounds can be rigorously enclosed. Subsequent
existence statements about $\Lcert_m$ allow the cutoff, growth radius,
and numerical precision to be refined; they do not refer to a fixed
choice of those parameters.

For the example in Section~\ref{sec:theory}, $R=4$ and $q=2$ give
$M_4^{\rm raw}<2.93\times10^{26}$ by \eqref{eq:growth}.
The computed enclosures give $|F_0|>2\times10^5$ and $|b_1|<2$.
Consequently $C_{1,4}<(2.93\times10^{26})(1+4\cdot2)/(2\times10^5)
<1.32\times10^{22}$. The two tail bounds in the example follow by
substituting $N=16$ and $32$ into \eqref{eq:tail}.

\subsection{Bounding the modulus of \texorpdfstring{$F$}{F} on a disk}\label{sec:disk-modulus}
A single upper bound on $|F|$ on the outer circle serves two purposes.
It gives a Cauchy estimate for all omitted residual coefficients. When
we sample on the inner circle, the same outer bound controls the error
in each weighted average. To obtain $M_R^{\rm raw}$ throughout the outer
disk, write $\sigma=\Re(s_0)$ and set

\[
 \sigma_*=\sigma-R,\qquad S=|s_0|+R,\qquad D=|s_0-1|+R,
 \qquad (S)_j=\prod_{h=0}^{j-1}(S+h).
\]
Choose an integer $q\ge1$ with $\sigma_*+2q>0$. Applying
Euler--Maclaurin summation to $\zeta$ and bounding its remainder
gives the following upper bound for $|F|$ on the disk.
\begin{equation}\label{eq:growth}
 M_R^{\rm raw}=1+D\left[
 \frac12+\sum_{k=1}^q\frac{|B_{2k}|(S)_{2k-1}}{(2k)!}
 +\frac{2(1+1/(2q))(S)_{2q+1}}
 {(2\pi)^{2q+1}(\sigma_*+2q)}\right].
\end{equation}
Here $B_{2k}$ are the Bernoulli numbers. To derive \eqref{eq:growth},
start with the Euler--Maclaurin representation of the zeta function
\cite[Eq.~25.2.10]{dlmf}. Writing $(s)_j=s(s+1)\cdots(s+j-1)$,
we have
\[
 \zeta(s)=\frac1{s-1}+\frac12+
 \sum_{k=1}^q\frac{B_{2k}(s)_{2k-1}}{(2k)!}
 -\frac{(s)_{2q+1}}{(2q+1)!}
 \int_1^\infty\frac{\widetilde B_{2q+1}(x)}{x^{s+2q+1}}\,dx.
\]
In the integral, the periodic Bernoulli function has a Fourier sine
series \cite[Eq.~24.8.2]{dlmf}. Bounding each sine in absolute value
by $1$ gives the first inequality below. The second follows by
comparing $\sum_{n=2}^{\infty}n^{-(2q+1)}$ with
$\int_1^\infty x^{-(2q+1)}\,dx$.
\[
 |\widetilde B_{2q+1}(x)|
 \le\frac{2(2q+1)!\zeta(2q+1)}{(2\pi)^{2q+1}},\qquad
 \zeta(2q+1)\le1+\frac1{2q}.
\]
Throughout the disk, $|s-1|\le D$, $|(s)_j|\le(S)_j$, and
$\Re(s)\ge\sigma_*$. Hence the integral of $|x^{-s-2q-1}|$ from $1$
to infinity is at most $1/(\sigma_*+2q)$. Multiplying the identity
for $\zeta(s)$ by $s-1$ and applying these bounds term by term gives
$|F(s)|\le M_R^{\rm raw}$ as in \eqref{eq:growth}. Continuity
includes $s=1$ if it lies in the disk. Dividing $M_R^{\rm raw}$ by a
positive lower bound for $|F_0|$ gives $M_R$ in \eqref{eq:tail}.

The estimate holds at every height $t$ under the stated condition
on $q$. Replacing each factor
$|s+h|$ by $S+h$ and each sine by $1$ can give a large overestimate.
At greater heights a sharper bound may reduce the work needed to
control the errors in \eqref{eq:tail-certificate} and \eqref{eq:alias}.

\subsection{Enclosing Taylor coefficients}\label{sec:coefficients}
We need the numbers $F_j=F^{(j)}(s_0)/j!$ for $0\le j\le N$.
For each coefficient we compute intervals guaranteed to contain
its real and imaginary parts. Both methods below use Arb/Acb arithmetic through
python-flint and FLINT to track rounding errors
\cite{flint,johansson-arb}.

\emph{Direct power-series evaluation.} Although the ordinary Dirichlet
series for $\zeta(s)$ diverges in the critical strip, Euler summation
gives, for $0<\Re(s)<1$ and positive integers $X$ tending to infinity
\cite[Eq.~25.2.8]{dlmf},
\[
 F(s)=\lim_{X\to\infty}
 \left[(s-1)\sum_{n=1}^{X}n^{-s}+X^{1-s}\right].
\]
The term $X^{1-s}$ cancels the growing part of the scaled partial sum.
For computation we use an Euler--Maclaurin formula with additional
correction terms and a rigorous remainder bound \cite{johansson-zeta}.
Given the linear polynomial $s_0+w$, the routine expands the pole-removed
function $g(s)=\zeta(s)-1/(s-1)$ at $s_0$ through degree $N$ in $w$.
Writing $g_j=g^{(j)}(s_0)/j!$, we have
\begin{equation}\label{eq:deflate}
\begin{aligned}
 F(s_0+w)
 &=1+(s_0+w-1)g(s_0+w)\\
 &=1+\bigl((s_0-1)+w\bigr)
        \bigl(g_0+g_1w+g_2w^2+\cdots\bigr).
\end{aligned}
\end{equation}
Comparing coefficients gives $F_0=1+(s_0-1)g_0$ and
$F_j=(s_0-1)g_j+g_{j-1}$ for $1\le j\le N$.
Using the computed enclosures for the $g_j$ in these formulas gives an
enclosure for each $F_j$. Multiplying by $j!$ then encloses $F^{(j)}(s_0)$.

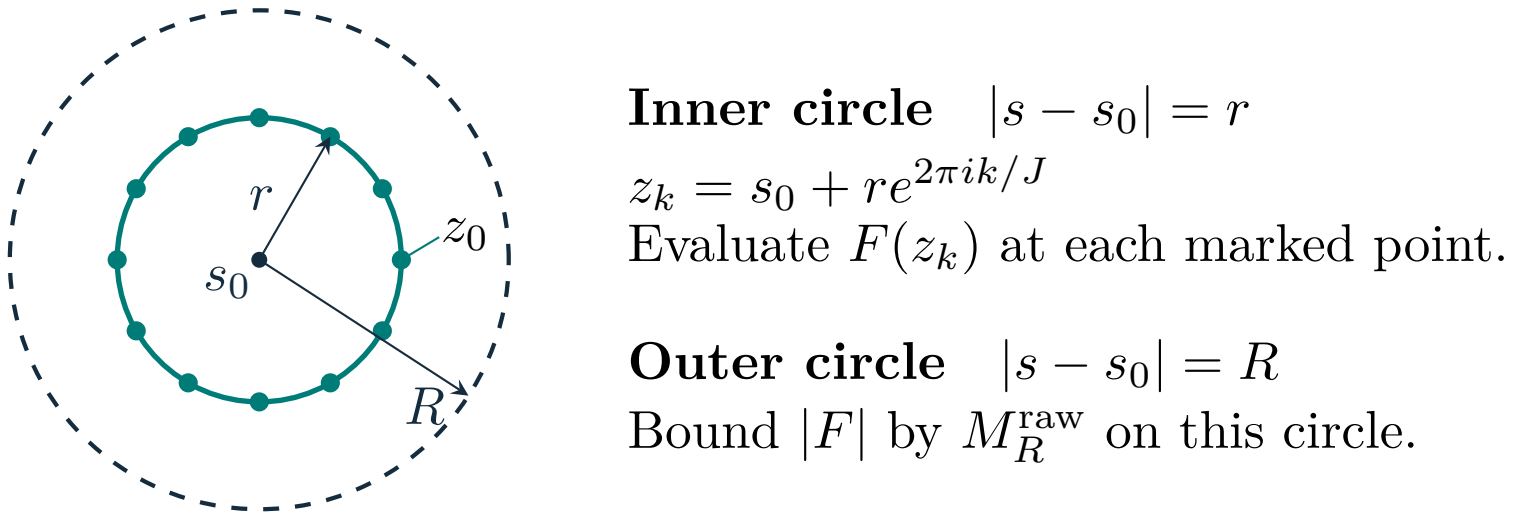
\begin{figure}[H]
\centering
\begin{tikzpicture}[font=\small,>=stealth]
  \draw[figInk,dashed,line width=.8pt] (0,0) circle (1.65);
  \draw[figTeal,line width=1pt] (0,0) circle (.94);
  \foreach \k in {0,...,11}{
      \fill[figTeal] ({30*\k}:.94) circle (1.8pt);}
  \draw[figInk,->] (0,0) -- (60:.94) node[midway,left] {$r$};
  \draw[figInk,->] (0,0) -- (-33:1.65) node[pos=.79,below] {$R$};
  \fill[figInk] (0,0) circle (1.5pt) node[below left,inner sep=1.2pt] {$s_0$};
  \draw[figTeal] (.94,0) -- (1.19,.15);
  \node[anchor=west,inner sep=1pt] at (1.16,.17) {$z_0$};
  \node[anchor=west,align=left] at (2.30,.98) {\textbf{Inner circle}\quad $|s-s_0|=r$};
  \node[anchor=west] at (2.30,.51) {$z_k=s_0+r e^{2\pi i k/J}$};
  \node[anchor=west] at (2.30,.08) {Evaluate $F(z_k)$ at each marked point.};
  \node[anchor=west] at (2.30,-.70) {\textbf{Outer circle}\quad $|s-s_0|=R$};
  \node[anchor=west] at (2.30,-1.16) {Bound $|F|$ by $M_R^{\rm raw}$ on this circle.};
\end{tikzpicture}
\caption{The two circles used to compute Taylor coefficients, illustrated with $J=12$ samples. The first point
is $z_0=s_0+r$. The outer bound controls the error in the weighted
average for $F_j$.}
\label{fig:sampling-circles}
\end{figure}

\emph{Evaluation at points on a circle.} Choose a radius $0<r<R$
and an integer $J>N$. Starting at $s_0+r$, proceed around the circle
in steps of angle $2\pi/J$. The resulting points are
$z_k=s_0+r\omega^k$, where $\omega=e^{2\pi i/J}$ and
$k=0,\ldots,J-1$. For example, with four points we evaluate $F$ at
$s_0+r$, $s_0+ir$, $s_0-r$, and $s_0-ir$. Either circle in
Figure~\ref{fig:sampling-circles} may enclose a zero of $F$ or pass
through one. Normalization requires only that $F(s_0)\ne0$.

To see how the values give a Taylor coefficient, put $w=re^{i\phi}$
in Cauchy's formula \eqref{eq:cauchy} for $g(w)=F(s_0+w)$. It gives
\[
 F_j=\frac{1}{2\pi r^j}\int_0^{2\pi}
              F(s_0+re^{i\phi})e^{-ij\phi}\,d\phi .
\]
Replacing the angular average by the average at the $J$ chosen angles
gives the finite sum
\begin{equation}\label{eq:dft}
 \widetilde F_j=\frac1{Jr^j}
  \sum_{k=0}^{J-1}F(s_0+r\omega^k)\omega^{-jk},\qquad 0\le j\le N.
\end{equation}
These weighted sums are the discrete Fourier transform of the samples.
The weight $\omega^{-jk}$ cancels the rotation of the $j$th Taylor
term around the circle. For example, with $J=4$, the first coefficient is approximated by
\[
 \widetilde F_1=
 \frac{F(s_0+r)-iF(s_0+ir)-F(s_0-r)+iF(s_0-ir)}{4r}.
\]
The constant cancels, the linear term contributes $F_1$, and the
degree-five term contributes $F_5r^4$. Degrees $1$ and $5$ agree on
the four sample directions, an example of \emph{aliasing}. In general,
the mean of $\omega^{(n-j)k}$ over $k$ equals $1$ when $J$ divides
$n-j$ and $0$ otherwise. Thus only degrees $j+hJ$ contribute, and absolute convergence gives
\[
 \widetilde F_j-F_j=\sum_{h=1}^{\infty} F_{j+hJ}\,r^{hJ}.
\]
Cauchy's estimate on the outer circle gives
$|F_{j+hJ}|\le M_R^{\rm raw}R^{-j-hJ}$. Summing the resulting
geometric series bounds the error from using only $J$ points.
\begin{equation}\label{eq:alias}
 |\widetilde F_j-F_j|
 \le M_R^{\rm raw}R^{-j}\frac{(r/R)^J}{1-(r/R)^J}.
\end{equation}
Interval arithmetic encloses the sample points, their function values,
and the weighted sums in \eqref{eq:dft}. Applying \eqref{eq:alias} to
these enclosures expands both component intervals by the indicated error bound.

This procedure uses analyticity of $F$ throughout the larger disk.
Equation \eqref{eq:alias}
bounds the error in each coefficient through degree $N$.
Equation \eqref{eq:tail-certificate} bounds the residual coefficients
of degree greater than $N$.

\subsection{A logarithmic index and Taylor cutoff}\label{sec:logarithmic}
The degree $N$ specifies how many Taylor coefficients must be enclosed.
The following proposition bounds both $m$ and $N$ in terms of height.

\begin{proposition}\label{prop:logarithmic}
Let $s_0=\sigma+it$ with $0<\sigma\le1$, $F(s_0)\ne0$, and
$d=d(s_0)$. The following statements hold for all sufficiently large $t$,
with constants independent of $\sigma$. In the relative-error assertion the threshold height may depend on $\varepsilon$.
\begin{enumerate}
\item For each fixed $0<\varepsilon<1$, the least index
$m_\varepsilon(s_0)$ satisfying $L_m(s_0)>(1-\varepsilon)d$ is
$O_\varepsilon(\log t)$.
\item There are fixed constants $R,C>0$ such that, for every $m\ge2$,
a cutoff $N=\max\{m-1,\lceil C(m+\log t)\rceil\}$ makes the tail
bound $T_{m-2,N,R}$ in \eqref{eq:tail} strictly smaller than the
largest retained coefficient root.
\end{enumerate}
Consequently, with sufficient working precision, a certified radius
$\Lcert_m(s_0)>(1-\varepsilon)d$ can be obtained with
$m,N=O_\varepsilon(\log t)$.
\end{proposition}

\begin{proof}
Write $d=d(s_0)$ and $A(w)=F(s_0+w)/F(s_0)$. The Riemann--von
Mangoldt formula first gives an upper bound for $d$ and bounds the
number of nearby zeros. We factor out those zeros and use averages
over disks to control the remaining factor. Together these estimates
bound the variation of $|A|$ on a circle of radius slightly smaller than $d$,
so \eqref{eq:order} gives the required index $m$. Finally, Cauchy's
estimates on two circles give a cutoff $N$ beyond which no residual
coefficient root can realize $\Gamma_m$.

\emph{How many zeros are nearby?}
Let $N_\zeta(T)$ count the nontrivial zeros with $0<\Im(\rho)\le T$,
counting multiplicities. The Riemann--von Mangoldt formula
\cite[Ch.~IX]{titchmarsh} states that, for all sufficiently large $T$,
\[
 N_\zeta(T)=\Phi(T)+E(T),\qquad
 \Phi(T)=\frac{T}{2\pi}\log\frac{T}{2\pi}-\frac{T}{2\pi},\qquad
 |E(T)|\le C_0\log T
\]
for an absolute constant $C_0$. For fixed $h>0$, subtract the count
at $t-h$ from the count at $t+h$. The main term increases by
$(h/\pi)\log t+O_h(1)$, by integration of
$\Phi'(y)=(2\pi)^{-1}\log(y/(2\pi))$. The remainder in the difference
of counts is $E(t+h)-E(t-h)$, the difference of the errors at the two
endpoints. For large $t$ its absolute value is at most
$C_0\log(t+h)+C_0\log(t-h)\le 2C_0\log t$.
Choose $h>2\pi C_0$. The main term then dominates this error for large $t$,
so there is a zero within vertical distance
$h$ of $s_0$. Its horizontal distance is at most $1$, including when $\sigma=1$. Thus
\[
 d\le D,\qquad D=\max\{2,\sqrt{1+h^2}\}.
\]
The same subtraction gives an upper bound $O(\log t)$ on the number
of zeros in any fixed-length height interval about $t$, enlarging the
interval slightly to include both endpoints.

\emph{Control of the factor left after removing these zeros.}
Write $\mathcal D(z,b)=\{s:|s-z|\le b\}$. Set $u=2+it$ and
$B=2D+4$. List the zeros in $\mathcal D(u,B)$, with multiplicities,
as $\rho_1,\ldots,\rho_k$. All are nontrivial for large $t$, so
$k=O(\log t)$. In the factorization
\[
 F(s)=G(s)\prod_{\nu=1}^k(s-\rho_\nu)
\]
the quotient $G$ extends analytically across each removed zero and is
nonzero on $\mathcal D(u,B)$. Put $M=\max_{|s-u|=2B}|F(s)|$.
The fixed-radius estimate \eqref{eq:growth} gives $M\le t^{c_1}$
for a fixed $c_1$. Every removed factor has modulus at least $B$ on
this outer circle and at most $B$ at $u$. The maximum modulus principle
gives $|G|\le M/B^k$ throughout $\mathcal D(u,2B)$, and
$B^k|G(u)|\ge|F(u)|$. We also have a lower bound at $u$ from the absolutely
convergent series at $u$. Indeed,
\[
 |\zeta(u)-1|\le\sum_{j=2}^\infty j^{-2}
 \le\tfrac14+\int_2^\infty y^{-2}\,dy=\tfrac34,\qquad |F(u)|\ge t/4.
\]

It remains to bound how small $|G|$ can be inside the disk. Put
$v(s)=\log(M/(B^k|G(s)|))$. Then $v\ge0$ on $\mathcal D(u,B)$ and
$v(u)\le\log(M/|F(u)|)=O(\log t)$. On a disk about $u$ containing
$\mathcal D(u,B)$ and free of zeros of $G$, an antiderivative of
$G'/G$ gives an analytic logarithm of $G$ after its value at $u$ is
chosen. Hence $v$ is a constant minus the real part of an analytic
function. Its value at the center of a disk equals its area average
there. Indeed, in the Taylor series about that center, every positive
power has circular average zero. Taking real parts and integrating the
circle averages over the radii gives the area average.

If $|s-u|\le B/2$, then $\mathcal D(s,B/2)\subseteq\mathcal D(u,B)$
by the triangle inequality (Figure~\ref{fig:area-average}). Since
$v\ge0$, the area-average identity gives
\[
 \pi(B/2)^2 v(s)=\int_{\mathcal D(s,B/2)}v\,dA
 \le\int_{\mathcal D(u,B)}v\,dA=\pi B^2v(u),
\]
where $dA$ denotes area. Dividing by the smaller area gives
$0\le v(s)\le4v(u)$.

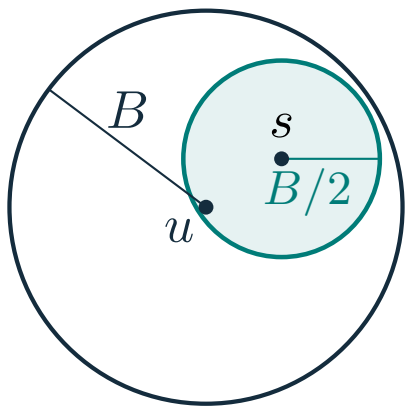
\begin{figure}[!htb]
\centering
\begin{tikzpicture}[x=1cm,y=1cm,font=\small]
  \draw[figInk,line width=.8pt] (0,0) circle (1.30);
  \filldraw[fill=figTeal!10,draw=figTeal,line width=.85pt]
    (.50,.32) circle (.65);
  \draw[figInk] (0,0)--(-1.04,.78) node[midway,above] {$B$};
  \draw[figTeal] (.50,.32)--(1.15,.32);
  \node[text=figTeal,font=\footnotesize] at (.67,.10) {$B/2$};
  \fill[figInk] (0,0) circle(1.4pt) node[below left,inner sep=2pt] {$u$};
  \fill[figInk] (.50,.32) circle(1.4pt);
  \node at (.50,.54) {$s$};
\end{tikzpicture}
\caption{The disks used in Proposition~\ref{prop:logarithmic}. When
$|s-u|\le B/2$, the shaded disk about $s$ lies within the disk about
$u$ and has one quarter of its area.}
\label{fig:area-average}
\end{figure}

For any $p,q$ in
$\mathcal D(u,B/2)$ we obtain
\[
 \frac{|G(p)|}{|G(q)|}=\exp(v(q)-v(p))\le e^{4v(u)}\le t^{c_2}
\]
with a fixed $c_2$. This estimate applies throughout $\mathcal D(s_0,d)$,
since $|s_0-u|<2$, $d\le D$, and $B/2=D+2$.

\emph{Choosing the Basic Family index.}
Fix $0<a<1$. For $|w|\le ad$, each removed zero is at least $d$ from
$s_0$, so the triangle inequality gives
\[
 (1-a)|s_0-\rho_\nu|\le|s_0+w-\rho_\nu|\le(1+a)|s_0-\rho_\nu|.
\]
Applying this to each factor and using the estimate for $G$ gives
\[
 H_a:=\frac{\max_{|w|\le ad}|A(w)|}{\min_{|w|\le ad}|A(w)|}
 \le t^{c_2}\left(\frac{1+a}{1-a}\right)^k\le t^{c_a},
\]
where $c_a$ depends only on $a$, since $k=O(\log t)$ uniformly in the
center. Put $n=m-1$ and $K=m-2$. Cauchy's estimates for $A$ and $1/A$
bound each of the $n$ products in $c_{K,\ell}$ by $H_a(ad)^{-\ell}$.
Taking the $\ell$-th root for $\ell\ge n$ gives
$\Gamma_m\le (nH_a)^{1/n}/(ad)$, as in \eqref{eq:order}. Thus
\[
 \frac{L_m}{d}\ge a r_m
 \exp\!\left(-\frac{\log n+c_a\log t}{n}\right).
\]
Take $a=1-\varepsilon/2$ and choose $b$ large enough that
$a e^{-c_a/b}>1-\varepsilon$. With $n=\lceil b\log t\rceil$,
we have $r_m\to1$, $(\log n)/n\to0$, and $(\log t)/n\to1/b$.
The displayed lower bound therefore exceeds $1-\varepsilon$ for all
sufficiently large $t$. This exhibits a successful index $m=n+1$, so
the least successful index is also $O_\varepsilon(\log t)$.

\emph{Choosing the Taylor cutoff.}
Fix $R=8B$ and put $x=R/d>4$. Keeping $x$ in the estimates allows $d$
to be arbitrarily small. At $a=1/2$, the identity $A(0)=1$ implies
$\max_{|w|\le d/2}|1/A(w)|\le H_{1/2}$. Cauchy's estimate for the
reciprocal coefficients then gives
\[
 |b_j|\le t^{c_{1/2}}(2/d)^j,\qquad j\ge0.
\]
The outer bound \eqref{eq:growth} gives $M_R^{\rm raw}\le t^{c_3}$,
uniformly in $\sigma$, since one fixed integer $q$ with $2q>R$ suffices.
To normalize, compare $F(s_0)$ with $F(u)$. Each removed factor
contributes at most $B/d\le x$ to the quotient $|F(u)|/|F(s_0)|$,
and the quotient of the $G$ factors is at most $t^{c_2}$. Together
with $|F(u)|\ge t/4$, this gives
$M_R=M_R^{\rm raw}/|F(s_0)|\le t^{c_4}x^k$. Consequently the constant
in \eqref{eq:tail} satisfies
\[
 C_{K,R}=M_R\sum_{j=0}^K|b_j|R^j
 \le t^{c_5}x^k(K+1)(2x)^K,\qquad
 \log^+ C_{K,R}\le c_6(m+\log t)\log x.
\]
Here $\log^+ y=\max\{0,\log y\}$. The second inequality follows by
taking logarithms and using $x>4$, $k=O(\log t)$, and $K=m-2$.
With $C=2c_6$ in the stated cutoff, division by $N+1$ and
exponentiation in \eqref{eq:tail} give
\[
 T_{K,N,R}\le\frac{\sqrt{x}}{R}=\frac{1}{d\sqrt{x}}
 <\frac{1}{2d}\le\frac{r_m}{d}<\Gamma_m .
\]
The last inequalities use $r_m\ge1/2$ and $L_m=r_m/\Gamma_m<d$ from
Theorem~\ref{thm:main}. Thus the largest coefficient root is among
the retained degrees $m-1,\ldots,N$. The strict gap allows the tail
test to succeed at sufficient working precision. For the index chosen
above, $L_m$ exceeds $(1-\varepsilon)d$ strictly, so tightening the
finite enclosures in \eqref{eq:computable} eventually gives
$\Lcert_m>(1-\varepsilon)d$ as well. On $\sigma=1$ the classical zero-free-line theorem guarantees $F(s_0)\ne0$. The stated cutoff for this index
satisfies $N=O_\varepsilon(\log t)$.
\end{proof}

At $t=10^k$ both the sufficient index and the number $N+1$ of Taylor
coefficients are $O_\varepsilon(k)$. For one such index, after the
coefficients are available, the direct reciprocal and residual formulas
use $O(m^2+mN)=O_\varepsilon(k^2)$ arithmetic operations and $O(N)$
coefficient-root evaluations. The proposition leaves the constants in
the sufficient cutoff unspecified. For a given center, the precision needed to resolve $F(s_0)$ and the
coefficient enclosures can grow as $s_0$ approaches a zero. The
proposition bounds the degrees at sufficient precision. Checking a
relative error numerically also requires an upper bound on $d(s_0)$,
as supplied by the independent reference distances in
Section~\ref{sec:accuracy}.

\section{Distance thresholds, nearby heights, and zero-free half-planes}\label{sec:rh}
Let $\mathcal Z$ be the complete zero set of $\zeta$, including the
trivial zeros. Write $d_\sigma(t)=\dist(\sigma+it,\mathcal Z)$ and
$a_\sigma=\sigma-1/2$. For $\sigma=7/8,11/12,1$ the horizontal
distances to the critical line are $3/8,5/12,1/2$, respectively.

\subsection{A distance criterion for RH and transfer to nearby heights}
\begin{proposition}[Distance criterion for RH]\label{prop:RH}
For each fixed $\sigma\in\{7/8,11/12,1\}$, RH is equivalent to
\begin{equation}\label{eq:RH-distance}
 d_\sigma(t)\ge a_\sigma\qquad\text{for all }t>0.
\end{equation}
\end{proposition}
\begin{proof}
Under RH the horizontal distance from $\sigma+it$ to each nontrivial
zero is $a_\sigma$; the trivial zeros are farther away. If RH fails,
symmetry gives a zero $\beta+i\gamma$ with $1/2<\beta<1$ and
$\gamma>0$ \cite[\S25.10]{dlmf}. For each of the three center lines,
$|\sigma-\beta|<a_\sigma$, contrary to \eqref{eq:RH-distance} at
$t=\gamma$.
\end{proof}

There is a formulation using only finite tests. For each positive
rational $t$ and rational $0<r<a_\sigma$, require a certificate that
$F(\sigma+it)\ne0$ and $\Lcert_m(\sigma+it)>r$ for some finite $m$.
Under RH we have $d_\sigma(t)\ge a_\sigma>r$, so the strict convergence
bound and finite refinement in Sections~\ref{sec:theory} and~\ref{sec:tail}
give the certificate. Conversely, let $r\uparrow a_\sigma$ through
rationals and then use continuity of $d_\sigma$ in $t$ to recover
\eqref{eq:RH-distance}. On $\Re(s)=1$ nonvanishing of the center is
already known. The universal quantifiers matter: a certificate at a
single center gives the following local information.

Take $\sigma=7/8$ and $a=3/8$.

\begin{proposition}[Transfer of a certificate]\label{prop:transfer}
If $d_{7/8}(t_0)\ge\ell>a$, then for every real $h$,
\begin{equation}\label{eq:transfer}
 d_{7/8}(t_0+h)\ge\ell-|h|.
\end{equation}
In particular, for $\delta=(\ell-a)/2$,
$d_{7/8}(t_0+h)\ge a+\delta>a$ whenever $|h|\le\delta$.
\end{proposition}
\begin{proof}
For every zero $\rho$ the triangle inequality gives
$|\rho-(7/8+i(t_0+h))|\ge|\rho-(7/8+it_0)|-|h|$.
Take the infimum over $\rho$.
\end{proof}
The larger open interval $|h|<\ell-a$ also gives $d_{7/8}(t_0+h)>a$.
This transfer yields the intervals in Table~\ref{tab:intervals} from
one radius per center, with no further zeta evaluations.

Under RH, at a zero ordinate $\gamma$ we have $d_{7/8}(\gamma)=a$,
and Theorem~\ref{thm:main} gives $L_m(7/8+i\gamma)<a$ for every
finite $m$. For any fixed $M$, continuity implies that all of
$L_2,\ldots,L_M$ remain below $a$ sufficiently close to $\gamma$.
Consequently, under RH the first index with $L_m(7/8+it)>a$ becomes
unbounded as $t$ approaches a zero ordinate through other heights.
For such other heights $d_{7/8}(t)>a$, and convergence ensures eventual
success. If $\Delta(t)=\min_\gamma|t-\gamma|$, the distance
to the nearest nontrivial zero under RH is
\begin{equation}\label{eq:gap}
 d_{\rm nt}(t)=\sqrt{a^2+\Delta(t)^2},\qquad
 d_{\rm nt}(t)-a=\frac{\Delta(t)^2}{d_{\rm nt}(t)+a}
 \sim\frac43\Delta(t)^2\quad(\Delta(t)\to0).
\end{equation}
The nearest trivial zero is at distance $\sqrt{(23/8)^2+t^2}$, and
$d_{7/8}(t)$ is the smaller of this distance and $d_{\rm nt}(t)$.
Near $\gamma$, a bound can therefore approximate $d_{7/8}(t)$ to one
percent and still fall below $3/8$. The two index searches in
Section~\ref{sec:experiments} answer different questions.

There is also a limitation on finite disk coverings. Each disk
obtained from a finite-order bound has positive clearance from
every zero. Finitely many such disks therefore leave a neighborhood
of each genuine zero uncovered, including points off the critical
line. A complete RH verification over a window containing zeros
would need an additional argument in those neighborhoods, such
as a local count with critical-line sign changes or the derivative test
in Proposition~\ref{prop:derivative-rectangle}.

Completeness of a list of isolated zeros requires a separate argument.
A disk certificate gives complementary information about where any
additional zero could lie.
For a prescribed tolerance $\varepsilon$, one can test coverage over a
whole interval of heights by the following criterion.

\begin{corollary}[Confinement by zero-free disks]\label{cor:confinement}
Fix $0<\varepsilon\le 1/4$ and a height interval $[A,B]$ with $0\le A<B$.
At finitely many centers $7/8+it_j$, let $\ell_j>3/8-\varepsilon$ be
certified zero-free radii. Define
\[
 h_j=\sqrt{\ell_j^2-(3/8-\varepsilon)^2}.
\]
If the intervals $(t_j-h_j,t_j+h_j)$ cover $[A,B]$, then every
nontrivial zero $\rho=\beta+i\gamma$ with $A\le\gamma\le B$
satisfies $|\beta-1/2|<\varepsilon$.
\end{corollary}
\begin{proof}
Take $t\in[A,B]$ and choose $j$ with $|t-t_j|<h_j$.
For $1/2+\varepsilon\le x\le1$, the maximum of $|x-7/8|$ is
$3/8-\varepsilon$, since this is at least $1/8$, the distance to
the right endpoint. Hence
\[
 |(x+it)-(7/8+it_j)|^2
 \le (3/8-\varepsilon)^2+(t-t_j)^2<\ell_j^2 .
\]
The certified disk excludes zeros along this whole horizontal segment.
Since $\beta+i\gamma$ and $1-\beta+i\gamma$ are zeros together,
reflection excludes the segment $0\le x\le 1/2-\varepsilon$ at the
same height. This proves the claim.
\end{proof}

A list of distinct critical-line zero ordinates also suggests where to
place the centers. For consecutive entries $\gamma_j<\gamma_{j+1}$,
set $t_j=(\gamma_j+\gamma_{j+1})/2$. Among heights in this gap, the
midpoint maximizes the smaller of the distances from $7/8+it$ to the
two listed zeros. The certified radius at $7/8+it_j$ accounts for
every zero, including any absent from the list. The union of the
resulting disks thus adds exclusion regions to the list of known zeros.
To conclude confinement on a specified interval $[A,B]$, one must
check the coverage in Corollary~\ref{cor:confinement}, including at
$A$ and $B$.

\subsection{Refining a zero-free boundary}\label{sec:variable}
Suppose the nontrivial zeros satisfy $\Re(\rho)\le w$ for some
$1/2<w<1$. At a zero ordinate $\gamma>0$,
$d_w(\gamma)\le w-\Re(\rho)$. Thus a uniform lower bound
$d_w(t)\ge r>0$ on all positive heights would move the boundary to
$w-r$. Even in the absence of such a uniform bound, finitely many
certified radii $\ell_j>0$ at $w+it_j$ give an explicit local improvement.
By the triangle inequality, with $x_+=\max\{x,0\}$,
\begin{equation}\label{eq:finite-envelope}
 h(t)=\max_j(\ell_j-|t-t_j|)_+\le d_w(t).
\end{equation}
At a zero ordinate, $h(\gamma)\le w-\Re(\rho)$.
Consequently $\Re(s)>w-h(\Im(s))$ is zero-free at positive heights.
The displacement is positive on precisely the intervals covered by
$|t-t_j|<\ell_j$.

If the boundary itself contains no zeros at positive heights, one
continuous displacement valid for every $t>0$ is
\[
 \delta(t)=\min\{L_2(w+it)/2,\ (w-1/2)/2,\ 1/(1+t)\}.
\]
It is positive and continuous by Theorem~\ref{thm:main} and
Proposition~\ref{prop:continuity}. At a zero ordinate
$\delta(\gamma)<d_w(\gamma)\le w-\Re(\rho)$, as required.
Continuity of the distance already gives existence of a displacement.
The computable radii in \eqref{eq:finite-envelope} give its size on
specified intervals. The boundary hypothesis is essential wherever a
strictly positive displacement is asserted.

\section{Computations at eight heights}\label{sec:experiments}
We use the heights $t=10^j$, $j=1,\ldots,8$, and write
$d_\sigma(t)=d(\sigma+it)$ for the distance from that center to the
nearest zero. Sections~\ref{sec:accuracy}--\ref{sec:validation}
give the results at $7/8+it$. Section~\ref{sec:eleven} repeats the
experiment at $11/12+it$ and compares the two lines.
Section~\ref{sec:first-percent} includes the classical line $\Re(s)=1$
and gives the least index attaining one-percent accuracy on each line.
For the original two-line experiment the nine tested Basic Family indices were $m=2^k$ for $k=1,\ldots,9$.
Write $m_{\max}=512$ for the largest of these indices.
We chose the program's common cutoff $N=2m_{\max}+128=1152$.
At each center we then computed, with $512$-bit working precision,
enclosures for all $N+1$ Taylor coefficients $F_j=F^{(j)}(s_0)/j!$,
from $F_0$ through $F_N$, and reused them for all nine indices.
For each index we verified that every omitted coefficient root was
smaller than the maximum in the retained block. The extra $128$
degrees are an implementation choice. Repeats with a smaller cutoff
are described in Sections~\ref{sec:validation} and~\ref{sec:eleven}.
For $t\le10^6$, coefficients were obtained by
\eqref{eq:deflate}. For $t=10^7,10^8$, we used
\eqref{eq:dft} with $r=2$, $R=8$, and $J=4096$.
The disk bound \eqref{eq:growth} uses $q$ Bernoulli correction terms,
$B_2,\ldots,B_{2q}$. For each growth radius $R$ we took the smallest
positive integer $q$ for which $7/8-R+2q>0$, the condition on the
remainder in that equation. At $t=10$, $R=16$ gives $q=8$.
At the other seven heights, $R=8$ gives $q=4$. These radii were
chosen independently of the reference zeros.
The scalar $r_m$ was enclosed by $160$ bisection steps.

\subsection{Accuracy and independent reference distances}\label{sec:accuracy}
\begin{figure}[!htbp]
\centering
\includegraphics[width=\linewidth]{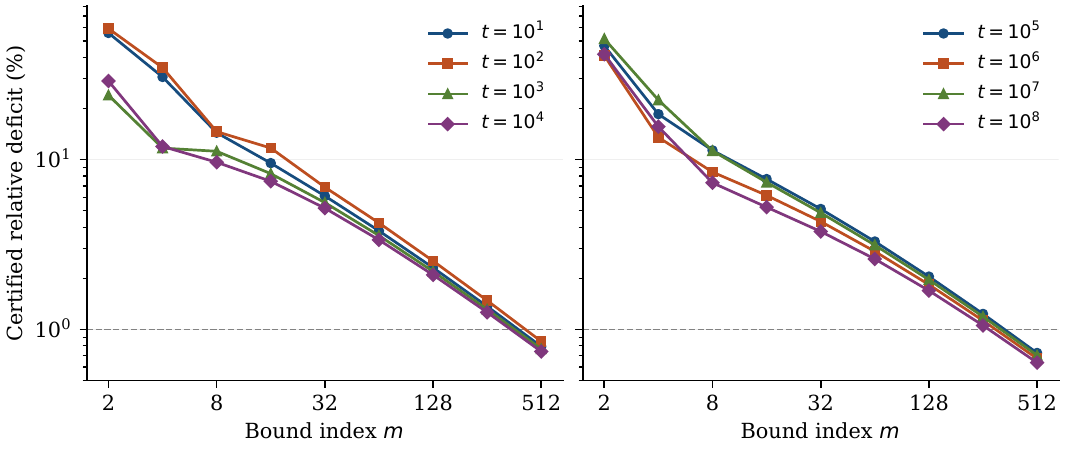}
\caption{Certified upper estimates of the relative deficit in percent.
The dashed line marks $1\%$. Markers indicate computed indices;
connecting segments are visual guides. The two panels separate the
eight heights for legibility.}
\label{fig:convergence}
\end{figure}

In Table~\ref{tab:main}, $\Lcert_{512}$ is the radius certified
using the Taylor coefficients at $7/8+it$. The next two columns
give an independent check. Their endpoints $d_-$ and $d_+$ bracket the actual
distance $d_{7/8}(t)$ to the nearest zero. They come from isolating
and counting zeros, as described below. In all eight cases the
relative deficit at $m=512$ is below $0.851\%$.
Figure~\ref{fig:convergence} displays the behavior over the nine
indices. These observations concern this finite test set and do
not assert a uniform convergence rate in $t$ or monotonicity in $m$.

\begin{table}[!htbp]
\centering\small
\caption{Certified lower radii at $7/8+it$ for $m=512$.
The independent endpoints satisfy $d_-\le d_{7/8}(t)\le d_+$.
Lower endpoints are rounded down and upper endpoints up.
The last column bounds $100(1-\Lcert_{512}/d_{7/8}(t))$ from above,
including rounding of the displayed lower radius.}
\label{tab:main}
\begin{tabular}{rrrrr}\toprule
$t$ & $\Lcert_{512}$ & $d_-$ & $d_+$ & Deficit (\%)\\\midrule
$10^{\phantom{1}}$ & 4.118748867 & 4.151695677 & 4.151695678 & 0.794\\
$10^2$ & 1.217054062 & 1.227490104 & 1.227490105 & 0.851\\
$10^3$ & 0.425741140 & 0.429030786 & 0.429030787 & 0.767\\
$10^4$ & 0.377830168 & 0.380650789 & 0.380650790 & 0.741\\
$10^5$ & 0.476156388 & 0.479642311 & 0.479642312 & 0.727\\
$10^6$ & 0.425255789 & 0.428137224 & 0.428137225 & 0.674\\
$10^7$ & 0.442104761 & 0.445237360 & 0.445237361 & 0.704\\
$10^8$ & 0.379020335 & 0.381448531 & 0.381448532 & 0.637\\
\bottomrule\end{tabular}
\end{table}

The reference calculation uses FLINT's certified zero-isolation
and total zero-count routines \cite{flint}. We first obtain a
candidate critical-line zero, then choose an integer $B$ larger
than its certified distance. In the band $(t-B,t+B)$ we isolate
distinct critical-line zeros and compare their number with the
difference of the total counts at the endpoints. Equality proves
that there are no missing zeros, including off-line zeros, in
that band. The widths $B$ are $6$ at $t=10$, $3$ at $t=100$,
and $2$ at the remaining heights; the respective counts are
$1,2,3,5,5,8,9,10$.
Nontrivial zeros outside the band are farther away by imaginary
separation. The trivial zeros and negative-ordinate zeros are
also checked to be farther away. Interval comparisons identify
a unique nearest zero in each example. These independent checks
establish the enclosures in Table~\ref{tab:main} without RH.

\subsection{Least indices exceeding the threshold and interval certificates}
Every integer index from $2$ through the first successful index
was tested. The target radius on this line is $3/8=0.375$.
Table~\ref{tab:threshold} certifies the least index $m_*$ with
$L_{m_*}(7/8+it)>3/8$. For example, at $t=10^4$ the upper bounds for
indices $2$ through $205$ are all at most $0.374984916288$, whereas the
certified lower bound at $206$ is $0.375005263947$. This comparison
proves minimality without any assumption of monotonicity in $m$.

The searches used stages $M=64,128,256,\ldots$, with
$N=2M+128$, $J$ the smallest power of two at least $2(N+1)$,
and precision $\max(320,M/2+256)$ bits. Only the first three
stages were needed. The radius of the circle of evaluation was $8$ at $t=10$
and $2$ elsewhere. Coefficients and the reciprocal series were
shared within each stage.

\begin{table}[tbp]
\centering\small
\caption{First crossing of $3/8$ at $7/8+it$. The third column gives
the certified lower bound at $m_*$, rounded down. The fourth gives the
largest certified upper bound among all earlier indices, rounded up.
A dash means $m_*=2$, the first admissible index. Times include all
stages of the search and exclude the independent zero calculation.}
\label{tab:threshold}
\begin{tabular}{rrrrr}\toprule
$t$ & First $m_*$ & $\Lcert_{m_*}$ & $\max_{2\le j<m_*}\overline L_j$ & Seconds\\\midrule
$10^{\phantom{1}}$ & 2 & 1.839535686306 & -- & 0.11\\
$10^2$ & 2 & 0.501930885851 & -- & 0.14\\
$10^3$ & 4 & 0.378887655345 & 0.372686791125 & 0.38\\
$10^4$ & 206 & 0.375005263947 & 0.374984916288 & 6.02\\
$10^5$ & 3 & 0.377452528515 & 0.255149485558 & 7.16\\
$10^6$ & 6 & 0.379654604820 & 0.373665249457 & 9.59\\
$10^7$ & 6 & 0.388998794080 & 0.368970460548 & 7.75\\
$10^8$ & 129 & 0.375025867746 & 0.374993129920 & 41.01\\
\bottomrule\end{tabular}
\end{table}

\begin{table}[tbp]
\centering\small
\caption{Intervals from Proposition~\ref{prop:transfer}.
For every $|t-t_0|\le\delta$, $d_{7/8}(t)\ge3/8+\delta>3/8$.
These decimals are exact arithmetic on downward-rounded radii.}
\label{tab:intervals}
\begin{tabular}{rrrr}\toprule
$t_0$ & $m$ & $\ell=\Lcert_m(7/8+it_0)$ & $\delta=(\ell-3/8)/2$\\\midrule
$10^7$ & 6 & 0.388998794080 & 0.006999397040\\
$10^8$ & 129 & 0.375025867746 & 0.000012933873\\
$10^7$ & 512 & 0.442104761420 & 0.033552380710\\
$10^8$ & 512 & 0.379020335594 & 0.002010167797\\
\bottomrule\end{tabular}
\end{table}
Table~\ref{tab:intervals} shows that increasing $m$ beyond the least
index exceeding the threshold can enlarge the certified interval substantially.
No new coefficient calculation is needed for this transfer.

\subsection{Validation}\label{sec:validation}
In all $72$ fixed-index cases, the residual-tail bound was below
a certified lower bound for the computed finite maximum.
At each of the first six heights we recomputed all nine bounds at $768$ bits. The
four smaller heights retained $N=1152$, while $10^5$ and $10^6$
used $N=768$ as an additional cutoff check. All $54$ displayed
twelve-decimal lower endpoints agreed, the enclosures overlapped,
and the tail tests passed.

At $10^7$ and $10^8$, the nine bounds were checked with a
different circle radius $r=3/2$, $N=768$, $J=2048$, and
$384$-bit precision. All $18$ lower endpoints agreed and the
tail tests passed. Direct power-series evaluation agreed with
the first derivative at both heights and with $64$ Fourier-derived
coefficients at $t=10^4$. Explicit reciprocal recursion was also
checked against series inversion at the first six heights.
Each consecutive-index search was repeated with $128$ additional
bits per stage. The first indices and lower endpoints agreed,
and every preceding upper bound remained below $3/8$.
These are consistency checks using different parameters and
algebraic constructions; both coefficient routes use the same
Arb/Acb arithmetic infrastructure.

\subsection{Changing the center line to \texorpdfstring{$11/12$}{11/12}}
\label{sec:eleven}
The distance-bound construction applies at any center where $F$ is
certifiably nonzero; it does not require a previously established
zero-free half-plane. To examine the dependence on the real part,
we repeated the eight-height study at $s_0=11/12+it$.
The normalized coefficients were recomputed at the new centers.
The horizontal distance to the critical line is now
$11/12-1/2=5/12=0.41\overline{6}$,
and the growth estimate \eqref{eq:growth} uses
$\sigma_*=11/12-R$. All other formulas retain their form.

\begin{table}[htbp]
\centering\small
\caption{Comparison of the two center lines. The lower radii and $d_-$
are rounded down, and $d_+$ is rounded up. Here
$d_-\le d_{11/12}(t)\le d_+$. The least indices are those
for which $L_m$ exceeds $3/8$ at $7/8+it$ and $5/12$ at $11/12+it$.}
\label{tab:eleven}
\setlength{\tabcolsep}{4pt}
\begin{tabular}{rrrrrrr}\toprule
 & \multicolumn{2}{c}{Lower radius at $m=512$}
 & \multicolumn{2}{c}{Distance at $11/12+it$}
 & \multicolumn{2}{c}{Least index}\\
$t$ & $7/8+it$ & $11/12+it$ & $d_-$ & $d_+$ & $3/8$ & $5/12$\\\midrule
$10^{\phantom{1}}$ & 4.118748867 & 4.122834454 & 4.155666385 & 4.155666386 & 2 & 2\\
$10^{2}$ & 1.217054062 & 1.230448315 & 1.240853765 & 1.240853766 & 2 & 2\\
$10^{3}$ & 0.425741140 & 0.462383314 & 0.465890037 & 0.465890038 & 4 & 5\\
$10^{4}$ & 0.377830168 & 0.418696501 & 0.421759569 & 0.421759570 & 206 & 263\\
$10^{5}$ & 0.476156388 & 0.509232577 & 0.512877039 & 0.512877040 & 3 & 4\\
$10^{6}$ & 0.425255789 & 0.462018383 & 0.465067301 & 0.465067302 & 6 & 7\\
$10^{7}$ & 0.442104761 & 0.477556688 & 0.480855922 & 0.480855923 & 6 & 6\\
$10^{8}$ & 0.379020335 & 0.419865149 & 0.422479695 & 0.422479696 & 129 & 165\\
\bottomrule\end{tabular}
\end{table}

The reference computations certify the same nearest critical-line
zero at both centers for each of these eight heights. Thus the
corresponding exact distances satisfy, on this test set,
\begin{equation}\label{eq:center-distance-change}
 d_{11/12}(t)^2-d_{7/8}(t)^2
 =\left(\frac5{12}\right)^2-\left(\frac38\right)^2
 =\frac{19}{576}.
\end{equation}
This identity is checked through the independent zero-isolation
calculations, rather than assumed from RH. Both the distances and
the computed lower bounds increase in this comparison, but so does
the target radius. For example, at $t=10^4$ the least index exceeding
the threshold increases from $206$ to $263$. These observations concern
the stated centers and do not assert monotonicity of $L_m$ in the
real part or a general ordering of these least indices.

The new primary runs used $N=1152$ and $512$-bit arithmetic,
with direct series through $t=10^6$ and Fourier coefficients at
$10^7$ and $10^8$. Repeats used $N=768$ and $640$ bits;
the Fourier repeats also changed the circle radius from $2$ to
$3/2$ and the number of evaluation points from $4096$ to $2048$.
All $72$ fixed-index lower endpoints agreed to twelve decimal
places, their enclosures overlapped, and the residual-tail tests passed.
The eight least indices also agreed, with every preceding
upper enclosure below $5/12$. At $m=512$, the relative deficits on
this new test set are below $0.839\%$, including the rounding in
Table~\ref{tab:eleven}.

The comparison reuses a single coefficient block for the
consecutive-index search. Its recorded timings therefore measure
a different work schedule from Table~\ref{tab:threshold} and are
not used for a speed comparison. Full fixed-index results and
all tested intervals through the least successful indices are supplied in the ancillary
files.

We repeated the computations on both lines at the eight additional heights
$t=5\times10^j$, $j=1,\ldots,8$. At all sixteen centers, the certified
radius $\Lcert_{512}$ was within $0.859\%$ of the separately certified
nearest-zero distance. At $t=50$ and $t=100$ on both lines, a second
implementation using an explicit Euler--Maclaurin sum reproduced the
lower radii for $m=16$ and $m=512$ to twelve decimal places after
downward rounding. It used the same interval-arithmetic library
and evaluated the sum without calling the library zeta routine.

\subsection{First indices for one-percent relative accuracy}\label{sec:first-percent}
For a fixed $0<\varepsilon<1$, define
\[
 m_\varepsilon(s_0)=\min\{m\ge2:L_m(s_0)>(1-\varepsilon)d(s_0)\}.
\]
Theorem~\ref{thm:main} ensures that this index exists. In
Table~\ref{tab:first-percent} the target is $0.99d(s_0)$, which
depends on the nearest zero at each center. The target in
Table~\ref{tab:eleven} is the horizontal distance to the critical line.

\begin{table}[htbp]
\centering\small
\caption{Each entry is the least index $m$ for which
$L_m(\sigma+it)>0.99d_\sigma(t)$. For example, at $7/8+10^4i$ the
first index attaining one-percent accuracy is $348$.}
\label{tab:first-percent}
\begin{tabular}{lrrrrrrrr}\toprule
$\sigma$ & \multicolumn{8}{c}{Height $t$}\\
\cmidrule(lr){2-9} & $10$ & $10^2$ & $10^3$ & $10^4$ & $10^5$ & $10^6$ & $10^7$ & $10^8$\\\midrule
$7/8$   & 383 & 419 & 365 & 348 & 339 & 302 & 323 & 277\\
$11/12$ & 381 & 412 & 356 & 338 & 328 & 290 & 312 & 264\\
$1$     & 376 & 398 & 338 & 320 & 307 & 266 & 287 & 246\\
\bottomrule\end{tabular}
\end{table}

We tested consecutive indices against the independent enclosure
$[d_-,d_+]$ for $d(s_0)$. At the first successful index
$\Lcert_m>0.99d_+$, and every preceding index had a certified upper
bound below $0.99d_-$. Many indices can be excluded using just the
first residual coefficient: \eqref{eq:reciprocal} gives
$c_{m-2,m-1}=-b_{m-1}$, so $L_m\le r_m/|b_{m-1}|^{1/(m-1)}$
when $b_{m-1}\ne0$. Otherwise, or when this test is inconclusive, we
use the full enclosure \eqref{eq:computable}. The search used
$N=767$, $J=1024$, and $576$-bit arithmetic.

The least successful index varies with the local zero configuration.
On $\Re(s)=7/8$ it is $383$ at height $10$, rises to $419$ at $10^2$,
and is $277$ at $10^8$. Proposition~\ref{prop:logarithmic} gives a
sufficient asymptotic order. It predicts no increase of the measured
minimum from one center to the next.

At each of the eight heights in Table~\ref{tab:first-percent}, the
one-percent target is reached at a smaller index on $\Re(s)=1$ than
on either interior line. On $\Re(s)=1$ all eight certified radii
$\Lcert_{512}$ are within $0.817\%$ of the reference distance.
Crossing the critical line can require a larger index. For example,
at $1+10^4i$ the nearest-zero distance is approximately $0.504252$,
so the one-percent target is about $0.499209$. It is first exceeded
at $m=320$. The first index giving a radius above $1/2$ is $m=402$,
compared with $206$ and $263$ for the corresponding crossings from
$7/8+10^4i$ and $11/12+10^4i$.

\section{Computational cost and scope}\label{sec:cost}
\subsection{Measured computation times}
The recorded runs used Python 3.12.14, python-flint 0.9.0,
FLINT 3.6.0, and SymPy 1.14.0, with one FLINT thread in a
Linux environment reporting an AMD EPYC 9V74 processor.
Table~\ref{tab:time} gives single-run wall-clock measurements.
They are not portable speed guarantees. The coefficient stage
dominates these runs. The switch from direct series to Fourier
coefficients also means that the table cannot be used to infer
an asymptotic growth law in $t$.

\begin{table}[H]
\centering\small
\caption{Elapsed seconds at $7/8+it$. \emph{All nine bounds} includes
the shared coefficient calculation and all nine radius tests. The last
column separately times isolating nearby zeros, certifying that the list
is complete, identifying the nearest zero, and enclosing its distance
$d_{7/8}(t)$.}
\label{tab:time}
\begin{tabular}{rlrrr}\toprule
$t$ & Coefficients & Coefficient time & All nine bounds & Nearest-zero check\\\midrule
$10^{\phantom{1}}$ & Direct series & 0.140 & 0.250 & 0.004\\
$10^2$ & Direct series & 0.147 & 0.327 & 0.011\\
$10^3$ & Direct series & 0.351 & 0.531 & 0.033\\
$10^4$ & Direct series & 1.459 & 1.653 & 0.174\\
$10^5$ & Direct series & 10.897 & 11.108 & 0.606\\
$10^6$ & Direct series & 89.315 & 89.496 & 2.265\\
$10^7$ & Fourier & 91.520 & 91.594 & 1.374\\
$10^8$ & Fourier & 90.440 & 90.509 & 1.532\\
\bottomrule\end{tabular}
\end{table}

For the consecutive-index search at $10^7$, coefficient
preparation took $7.741$ seconds, bound tests $0.003$ seconds,
and the total was $7.745$ seconds. At $10^8$, the corresponding
times were $40.775$, $0.225$, and $41.009$ seconds. The totals
include preparation and other overhead. These figures sum the times for the stages of the consecutive-index
search. Table~\ref{tab:time} reports the separate experiment with
nine fixed indices per height.

\subsection{Arithmetic cost and working precision}
Proposition~\ref{prop:logarithmic} bounds the number of coefficients
needed at fixed relative accuracy. We consider the arithmetic required
once those coefficients are available.

If a suitable index $M$ is already known, it can be tested
directly. Finding the smallest suitable index additionally
requires excluding all earlier ones; monotonicity of $L_m$
is not assumed. After coefficients through $N\ge M-1$ are
available, direct reciprocal recursion costs $O(M^2)$ arithmetic
operations. The update
\begin{equation}\label{eq:update}
 c_{K+1,\ell}=c_{K,\ell}+b_{K+1}\alpha_{\ell-K-1},
 \qquad \ell\ge K+2,
\end{equation}
allows all consecutive residuals to be formed with $O(MN)$
updates, together with $O(MN)$ coefficient-root evaluations.
The implemented code instead uses FLINT series inversion and
multiplication for each residual. No timing claim for the
alternative update is inferred from the measured runs.

Computing the Taylor coefficients accounted for most of the time in
these runs. The Fourier method uses $J$ certified function evaluations
and an $O(J\log J)$ arithmetic transform. The cost per evaluation
depends on height and working precision. The choices of $N$, $J$, and
precision must also resolve the residual tail and the margin above the
target radius.

At every height in Table~\ref{tab:time} the nearest-zero reference was
faster than the joint calculation of nine bounds. For a comparison
with one bound we fixed the center $s_0=7/8+10i$ and the same requested
disk radius $b=4.118$ for all three methods below. The reference distance
in Table~\ref{tab:main} gives $b>0.99d(s_0)$.

The Basic Family calculation used $m=512$, $N=1152$ and $R=16$.
For a Taylor-polynomial comparison, let $P$ have as coefficients
the exact midpoints of the enclosures of $F_0,\ldots,F_{48}$.
FLINT isolated all $48$ roots $z_j$ of $P$ outside $|w|\le b$.
If $p_{48}$ is the leading coefficient, interval arithmetic gave
\[
  |P(w)|\ge |p_{48}|\prod_{j=1}^{48}(|z_j|-b)>1.34\times10^{-8}
  \qquad (|w|=b).
\]
The coefficient enclosure errors plus the Cauchy tail
$M_R^{\rm raw}(b/R)^{49}/(1-b/R)$ gave
$|F(s_0+w)-P(w)|<2.79\times10^{-15}$ there.
Rouch\'e's theorem therefore certifies the same zero-free disk.
The third method isolates nearby zeta zeros and certifies completeness
as in Section~\ref{sec:accuracy}.

Median elapsed times over six runs after warm-up, at $512$ bits on
one thread, were 0.156 seconds for the single Basic Family bound,
0.0157 seconds for the Taylor-polynomial test, and 0.00343 seconds for
zero isolation and counting. Each method recomputed its own inputs.
These times concern one prescribed disk. The Basic Family calculation
also returns a radius, and zero isolation additionally encloses the
nearest-zero distance. The precision and total bit cost required at
general heights, especially when a requested radius is very close to
$d(s_0)$, remain open.

\subsection{A complementary upper bound and a test at height
\texorpdfstring{$10^{14}$}{10 to the power 14}}\label{sec:high-certificate}
A certified approximation to even one zero gives a complementary
upper bound. Suppose a zero-isolation routine returns a center $c$
and a radius $\varepsilon$ guaranteeing that some zeta zero $\rho$
satisfies $|\rho-c|\le\varepsilon$. Then
\[
 \Lcert_m\le d(s_0)\le |s_0-\rho|
             \le |s_0-c|+\varepsilon .
\]
Here $\varepsilon$ measures the uncertainty in the location of the
isolated zero. The triangle inequality gives the upper endpoint even
if another zero lies closer to $s_0$. The independent reference
calculations in Section~\ref{sec:accuracy} also counted the nearby
zeros to certify which one was nearest.

At $s_0=7/8+iT$, $T=10^{14}$, the downward-rounded certified radii were
\[
  \Lcert_{16}=0.376566653031,\qquad \Lcert_{512}=0.405105026307 .
\]
Thus $m=16$ already gives a zero-free disk crossing the critical line.
For an independent comparison, we isolated four zeros on the critical
line between heights $T-1/2$ and $T+1/2$. The total zero count in this
band was also four. The nearest of the four had ordinate approximately
$T+0.159176103$ and certified distance
$0.407384377<d(s_0)<0.407384379$. Every zero outside the band is
at least $1/2$ away vertically. The relative deficit of the displayed
$\Lcert_{512}$ is therefore less than $0.560\%$.

At this center the first index attaining one-percent relative accuracy
is $m_{0.01}=217$. All indices $2\le m\le216$ had upper bounds at most
$0.403300536512$, the largest occurring at $m=210$. At $m=217$ the
certified lower endpoint was $0.403371271579$.
The independent enclosure for $0.99d(s_0)$ lies strictly between these
two values, establishing minimality.

The two coefficient grids used sampling radius $r=3/4$, so that
every sample had $\Re(s)\ge 1/8$. The first used $(J,N,R)=(192,191,11/4)$.
The second used $(768,767,8)$ and reused all 192 samples. The samples were
evaluated at 384 bits and the bounds at 768 bits.
With eight sampling workers the first stage took 109 seconds and the two
stages together took 413 seconds.

At $1+iT$ the first radius exceeding $1/2$ occurs at $m=16$, with
$\Lcert_{16}=0.504661194084$. The first index for one-percent accuracy
is $135$, and $\Lcert_{512}=0.522102789817$. To obtain the coefficients
at this center we translated the Taylor expansion from $7/8+iT$
by $1/8$, bounding the omitted terms by Cauchy's estimate.
For the reference distance we widened the counting window to
$|\gamma-T|\le17/32$. It contains the same four critical-line zeros,
and the nearest has distance between $0.5247256727$ and $0.5247256730$
from $1+iT$. This upper endpoint is less than $17/32$, so zeros outside
the window are farther away.

\begin{figure}[H]
\centering
\includegraphics[width=0.88\linewidth]{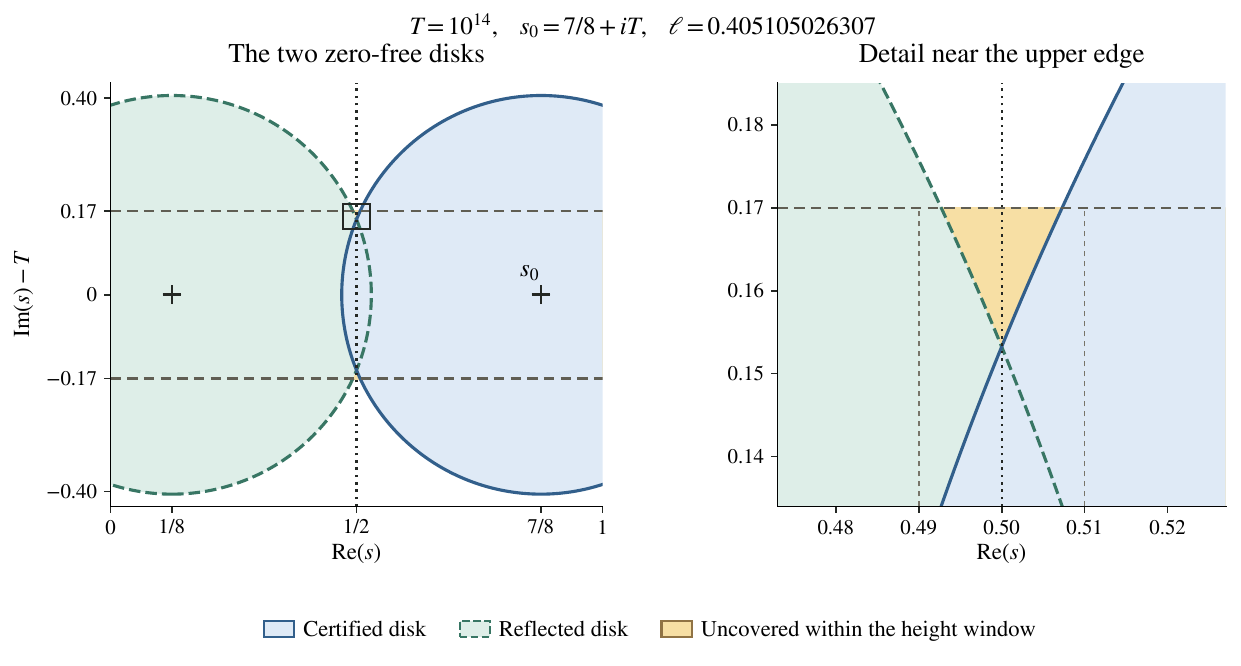}
\caption{Confinement at height $T=10^{14}$. The disk centered at
$7/8+iT$ and its reflection about the critical line exclude zeros
in the shaded disks. The horizontal dashed lines mark $\Im(s)-T=\pm0.17$. The right panel enlarges the boxed region at the
upper edge. Within the height window, the uncovered region lies strictly
between the vertical lines $\Re(s)=0.49$ and $\Re(s)=0.51$.}
\label{fig:confinement}
\end{figure}

Returning to $7/8+iT$, the radius $\ell=\Lcert_{512}$ alone also confines every nontrivial zero
in a short height interval. Take $\varepsilon=0.01$ in
Corollary~\ref{cor:confinement}. The right-hand rectangle
$0.51\le\Re(s)\le1$, $|\Im(s)-T|\le0.17$, lies inside the certified
disk, since even its farthest corners satisfy
\[
 (7/8-0.51)^2+0.17^2=0.162125<\ell^2.
\]
Figure~\ref{fig:confinement} shows the certified disk and its
reflection, which gives the exclusion on the left. Thus every nontrivial zero $\beta+i\gamma$ with
$|\gamma-10^{14}|\le0.17$ satisfies $0.49<\beta<0.51$.
This confinement follows from the certified disks alone.
To place all zeros in the window exactly on the critical line, one
can use the count and isolation in the larger band above or apply the
derivative test of Section~\ref{sec:window-timing}.

\subsection{Verification on a continuous range and confinement in selected windows}
\label{sec:window-timing}

Suppose that at $s_0=\sigma+it$, with $1/2<\sigma\le1$ and $F(s_0)\ne0$, we have certified a lower bound $\ell=\Lcert_m(s_0)>0$ on the distance to the nearest zero of $\zeta$. What does this tell us about the zeros over an interval of heights around $t$? The open disk $D(s_0,\ell)$ is zero-free. A nontrivial zero $\beta+i\gamma$ would have a reflected zero $(1-\beta)+i\gamma$, so the reflected disk also excludes nontrivial zeros. The question is how much of the critical strip these two disks cover.

\paragraph{Which center can reach the critical line?}
Write $c=1/2+it$ and $a=\sigma-1/2$. For a prescribed $s_0$, a zero-free open disk centered there can contain $c$ exactly when $d(s_0)>a$, where $d(s_0)$ is the distance to the nearest zero. In this case $L_m(s_0)\to d(s_0)$, so a sufficiently large index and sufficiently accurate computation can certify $\ell>a$. Knowing only that $\zeta(c)\ne0$ leaves open the possibility of a closer off-line zero.

If we are free to choose the center, every $c$ with $\zeta(c)\ne0$ admits such a disk. Continuity gives a zero-free neighborhood of $c$, and the bound applied at $c$ itself gives a radius $r>0$. Choose $s_0=c+a$ with $0<a<\min\{r/2,1/2\}$. The disk $D(s_0,r-a)$ lies in $D(c,r)$ and has radius $r-a>a$. It therefore contains a neighborhood of $c$, including a small rectangle crossing the critical line. This local observation explains why the position of the center matters.

\paragraph{How large a rectangle?}
If $\ell>a$, the disk contains $D(c,\ell-a)$ and hence every rectangle centered at $c$ whose half-diagonal is less than $\ell-a$. Reflection can give a wider rectangle. For $I=[t-h,t+h]$, let $Q(I)=\{x+iy:0\le x\le1,\ y\in I\}$. To clear this \emph{full-width} cell, it suffices that $D(s_0,\ell)$ contain all four corners of its right half. Convexity clears that half and reflection clears the other. The farthest corner is at distance $\sqrt{\delta^2+h^2}$, where $\delta=\max\{a,1-\sigma\}$. Thus, if $\ell>\delta$, every half-height
\[
                  0<h<\sqrt{\ell^2-\delta^2}
\]
gives a zero-free cell. On the line $\sigma=7/8$ used below, $\delta=a=3/8$. A disk that crosses the critical line therefore clears the full width for some positive range of heights.

\begin{figure}[H]
\centering
\begin{tikzpicture}[x=3.65cm,y=3.65cm,>=stealth,
   every node/.style={font=\small}, edge/.style={draw=figInk,line width=.85pt},
   crit/.style={draw=figInk,densely dotted,line width=.7pt},
   sign/.style={circle,draw=figRust,text=figRust,fill=white,inner sep=0pt,
               minimum size=12pt,font=\small\bfseries}]
\def\diskradius{0.4825}
\begin{scope}
 \node[font=\small\bfseries] at (.50,.65) {Middle half of the grid interval};
 \fill[figTeal!10] (.875,0) circle[radius=\diskradius];
 \fill[figTeal!13] (0,-.25) rectangle (1,.25);
 \draw[figTeal,line width=.9pt] (.875,0) circle[radius=\diskradius];
 \draw[figTeal,dashed,line width=.8pt] (.125,0) circle[radius=\diskradius];
 \draw[edge] (0,-.25) rectangle (1,.25);
 \draw[crit] (.5,-.25)--(.5,.25);
 \draw[figTeal,thin] (.875,0)--(.5,.25);
 \fill[figInk] (.875,0) circle[radius=.022];
 \node[anchor=north east,inner sep=1.5pt] at (.875,-.013) {$s_0$};
 \foreach \x/\v in {0/0,.5/{1/2},1/1}{
    \node at (\x,-.61) {$\v$};}
 \foreach \y/\v in {-.25/111.25,0/111.5,.25/111.75}{
    \node[anchor=east,inner sep=1.4pt] at (-.38,\y) {$\v$};}
\end{scope}
\begin{scope}[xshift=7.80cm]
 \definecolor{uncoveredCell}{HTML}{F4CA78}
 \node[font=\small\bfseries] at (.5,.65) {Full grid interval};
 % Plot [111,112] in coordinates (real part, height minus 111.5).
 \fill[uncoveredCell] (0,-.5) rectangle (1,.5);
 \begin{scope}
  \clip (0,-.5) rectangle (1,.5);
  \fill[figTeal!13] (.875,0) circle[radius=\diskradius];
  \fill[figTeal!13] (.125,0) circle[radius=\diskradius];
 \end{scope}
 \draw[figTeal,line width=.9pt] (.875,0) circle[radius=\diskradius];
 \draw[figTeal,dashed,line width=.8pt] (.125,0) circle[radius=\diskradius];
 \draw[crit] (.5,-.5)--(.5,.5);
 \draw[edge] (0,-.5) rectangle (1,.5);
 \draw[edge,->] (.16,-.5)--(.33,-.5);
 \draw[edge,->] (1,-.04)--(1,.15);
 \draw[edge,->] (.84,.5)--(.67,.5);
 \draw[edge,->] (0,.04)--(0,-.15);
 \fill[figInk] (.875,0) circle[radius=.022];
 \node[anchor=north east,inner sep=1.5pt] at (.875,-.013) {$s_0$};
 \foreach \y/\v in {-.5/{+},0/{-},.5/{+}}{
   \node[sign,minimum size=10pt] at (.5,\y) {$\v$};}
 \foreach \x/\v in {0/0,.5/{1/2},1/1}{
    \node at (\x,-.61) {$\v$};}
 \foreach \y/\v in {-.5/111,0/111.5,.5/112}{
    \node[anchor=east,inner sep=1.4pt] at (-.39,\y) {$\v$};}
\end{scope}
\end{tikzpicture}
\caption{One center and one radius, with two choices of half-height. The certified disk (solid) and its reflection (dashed) cover the green region. Gold marks the two gaps. The arrows trace the contour. The circled signs are those of Hardy's $Z(v)$ from \eqref{eq:hardy-Z} at $v=111$, $111.5$, and $112$.}
\label{fig:counting-cells}
\end{figure}
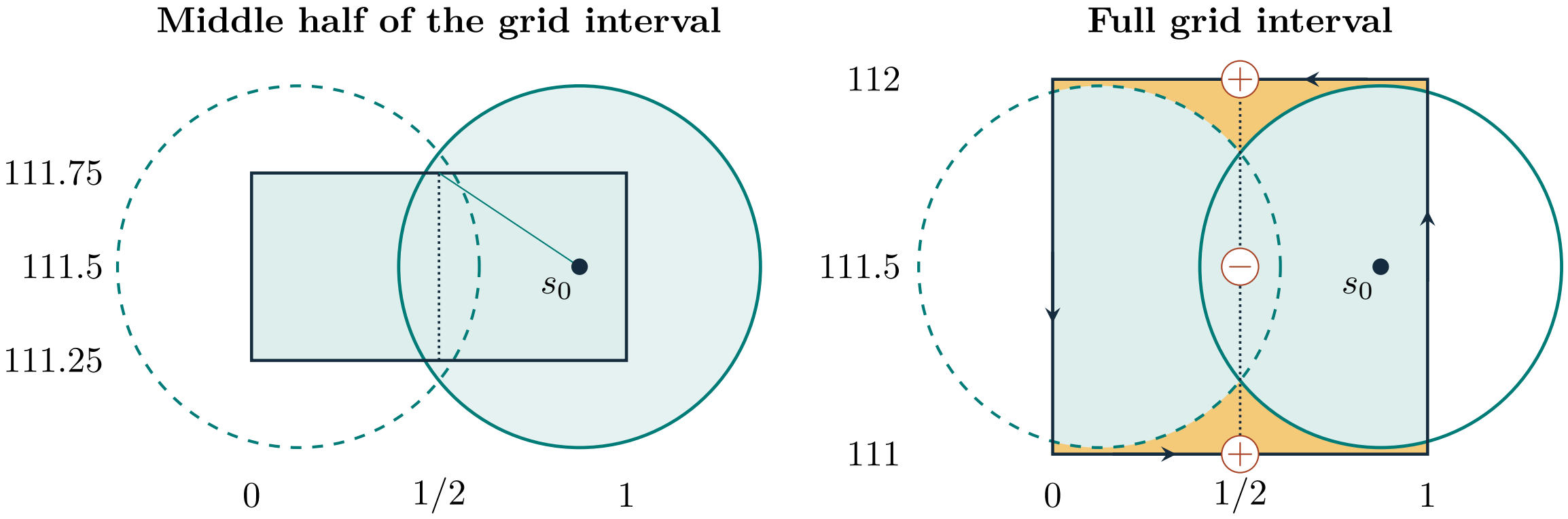

\paragraph{Choosing the centers for the experiment.}
We fixed the unit intervals $I_j=[j,j+1]$, $j=0,\ldots,999$, before computing any zero information. The integer heights are their \emph{edges}. Each \emph{center} lies at $7/8+(j+1/2)i$, at a half-integer height. For $j=111$ this gives $s_0=7/8+111.5i$ and $\Lcert_{16}(s_0)\approx0.482512$. Both panels of Figure~\ref{fig:counting-cells} use the same disk with radius rounded down to $0.4825$. For the middle half of $I_{111}$, $h=1/4$ and the corner distance is $\sqrt{13}/8<0.4825$. For the whole unit interval, $h=1/2$ and the corner distance is $5/8$, so two gaps remain.

To interpret the circled signs in the right panel, define Hardy's
real-valued $Z$-function for real $v$ by
\begin{equation}\label{eq:hardy-Z}
 Z(v)=e^{i\vartheta(v)}\zeta(1/2+iv),\qquad
 \vartheta(v)=\Im\log\Gamma(1/4+iv/2)-(v/2)\log\pi .
\end{equation}
Here $\log\Gamma$ is continued along the indicated line from its real
value at $1/4$ (see \cite[\S4.17, p.~89]{titchmarsh} and
\cite[eqs.~(25.10.1)--(25.10.2)]{dlmf}). The phase factor never
vanishes, so $Z(v)=0$ exactly when $1/2+iv$ is a zero of $\zeta$.

\paragraph{What if the disk falls short?}
If $\ell<a$, the open disk and its reflection leave a gap of width $2(a-\ell)$ at height $t$. At $\ell=a$ the two circles are tangent at $c$ and their open disks still leave $c$ uncovered. Shortening the height interval cannot clear $c$ with these disks. We can instead ask whether they confine every possible zero in $Q(I)$ to $|\operatorname{Re}(s)-1/2|<\varepsilon$. For $0<\varepsilon<1/2$, move the left edge of the right-hand rectangle to $1/2+\varepsilon$. The same corner calculation gives the sufficient test
\[
         h^2+\max\{|a-\varepsilon|,\,1-\sigma\}^2<\ell^2 .
\]
If this holds, the disk covers $1/2+\varepsilon\le\operatorname{Re}(s)\le1$ throughout $I$, and reflection gives the corresponding exclusion on the left (Corollary~\ref{cor:confinement}).

\begin{figure}[H]
\centering
\begin{tikzpicture}[every node/.style={font=\small},>=stealth]
\definecolor{gapGold}{HTML}{F4CA78}
\begin{scope}[x=4.0cm,y=4.0cm]
 \node[font=\small\bfseries] at (.5,.575) {Disk and reflection};
 \foreach \x in {.125,.875}{\fill[figTeal!13] (\x,0) circle[radius=.374909];}
 \draw[figTeal,line width=.9pt] (.875,0) circle[radius=.374909];
 \draw[figTeal,line width=.9pt,dashed] (.125,0) circle[radius=.374909];
 \draw[figInk,line width=.45pt] (0,-.01) rectangle (1,.01);
 \draw[figInk,densely dotted] (.5,-.4)--(.5,.4);
 \fill[figInk] (.875,0) circle[radius=.018];
 \node[below] at (.875,-.035) {$s_0$};
 \foreach \x/\lab in {0/0,.5/{1/2},1/1}{\node at (\x,-.465) {$\lab$};}
 \node at (.5,-.65) {$\operatorname{Re}(s)$};
 \node[anchor=east,inner sep=2pt] at (-.27,0) {$489.50$};
\end{scope}
% Two square details with the same metric on the real and imaginary axes.
% X=(Re(s)-1/2)/q and Y=(Im(s)-489.5)/q, for q=0.06 or 0.0003.
% Each arc uses X(Y)=(a-sqrt(r^2-(qY)^2))/q, a=3/8, r=0.374909.
\def\gapdetail#1#2{%
  \fill[gapGold] (-1,-1) rectangle (1,1);
  \foreach \side in {-1,1}{
    \begin{scope}[xscale=\side]
      \fill[figTeal!13] (1,-1)--plot[smooth] coordinates {#1}--(1,1)--cycle;
      \ifnum\side=1
        \draw[figTeal,line width=#2] plot[smooth] coordinates {#1};
      \else
        \draw[figTeal,line width=#2,dash pattern=on 2pt off 1.3pt]
          plot[smooth] coordinates {#1};
      \fi
    \end{scope}
  }
  \draw[figInk!55,thin] (-1,-1) rectangle (1,1);}
\begin{scope}[shift={(8.0cm,0cm)},x=1.63cm,y=1.63cm]
 \node[font=\small\bfseries] at (0,1.40) {Near the critical line};
 \def\outerarc{(0.0820551,-1.00) (0.0741564,-0.95) (0.0666721,-0.90) (0.0596007,-0.85) (0.0529407,-0.80) (0.0466909,-0.75) (0.0408500,-0.70) (0.0354168,-0.65) (0.0303904,-0.60) (0.0257696,-0.55) (0.0215536,-0.50) (0.0177417,-0.45) (0.0143329,-0.40) (0.0113267,-0.35) (0.0087226,-0.30) (0.0065199,-0.25) (0.0047183,-0.20) (0.0033174,-0.15) (0.0023169,-0.10) (0.0017167,-0.05) (0.0015167,0.00) (0.0017167,0.05) (0.0023169,0.10) (0.0033174,0.15) (0.0047183,0.20) (0.0065199,0.25) (0.0087226,0.30) (0.0113267,0.35) (0.0143329,0.40) (0.0177417,0.45) (0.0215536,0.50) (0.0257696,0.55) (0.0303904,0.60) (0.0354168,0.65) (0.0408500,0.70) (0.0466909,0.75) (0.0529407,0.80) (0.0596007,0.85) (0.0666721,0.90) (0.0741564,0.95) (0.0820551,1.00)}
 \gapdetail{\outerarc}{.46pt}
 \foreach \v/\lab in {-.1666667/{489.49},.1666667/{489.51}}{
   \draw[figInk!66,thin] (-1,\v)--(1,\v);
   \node[font=\scriptsize,anchor=east,inner sep=1.5pt] at (-1,\v) {$\lab$};}
 \draw[figInk,line width=.38pt] (-.005,-.005) rectangle (.005,.005);
 \foreach \x/\lab in {-1/{0.44},0/{0.50},1/{0.56}}{
   \node[anchor=north,inner sep=2pt] at (\x,-1) {$\lab$};}
 \node at (0,-1.57) {$\operatorname{Re}(s)$};
\end{scope}
\begin{scope}[shift={(12.30cm,0cm)},x=1.21cm,y=1.21cm]
 \node[font=\small\bfseries] at (0,1.89) {Midpoint detail};
 \def\innerarc{(0.3037334,-1.00) (0.3036944,-0.95) (0.3036574,-0.90) (0.3036224,-0.85) (0.3035894,-0.80) (0.3035584,-0.75) (0.3035294,-0.70) (0.3035024,-0.65) (0.3034774,-0.60) (0.3034544,-0.55) (0.3034334,-0.50) (0.3034144,-0.45) (0.3033973,-0.40) (0.3033823,-0.35) (0.3033693,-0.30) (0.3033583,-0.25) (0.3033493,-0.20) (0.3033423,-0.15) (0.3033373,-0.10) (0.3033343,-0.05) (0.3033333,0.00) (0.3033343,0.05) (0.3033373,0.10) (0.3033423,0.15) (0.3033493,0.20) (0.3033583,0.25) (0.3033693,0.30) (0.3033823,0.35) (0.3033973,0.40) (0.3034144,0.45) (0.3034334,0.50) (0.3034544,0.55) (0.3034774,0.60) (0.3035024,0.65) (0.3035294,0.70) (0.3035584,0.75) (0.3035894,0.80) (0.3036224,0.85) (0.3036574,0.90) (0.3036944,0.95) (0.3037334,1.00)}
 \gapdetail{\innerarc}{.65pt}
 \draw[figInk!65,densely dotted,line width=.38pt] (0,-1)--(0,1);
 \draw[figInk,->,line width=.50pt] (-.90,0)--(-.307,0);
 \draw[figInk,->,line width=.50pt] (.90,0)--(.307,0);
 \node[font=\small] at (0,-1.42) {Gap width};
 \node[font=\small] at (0,-1.80) {$0.000182$};
\end{scope}
\end{tikzpicture}
\caption{The disk and its reflection fall just short of the critical line. Each enlargement uses equal scales on both axes. In the middle panel the horizontal rules mark the heights $489.49$ and $489.51$. The rightmost square magnifies the midpoint at $1/2+489.50i$ and has side length $0.0006$. Gold marks the gap between the circular boundaries. Its width is $0.000182$ at the midpoint and approximately $0.000449$ at either end of the height interval.}
\label{fig:short-disk}
\end{figure}
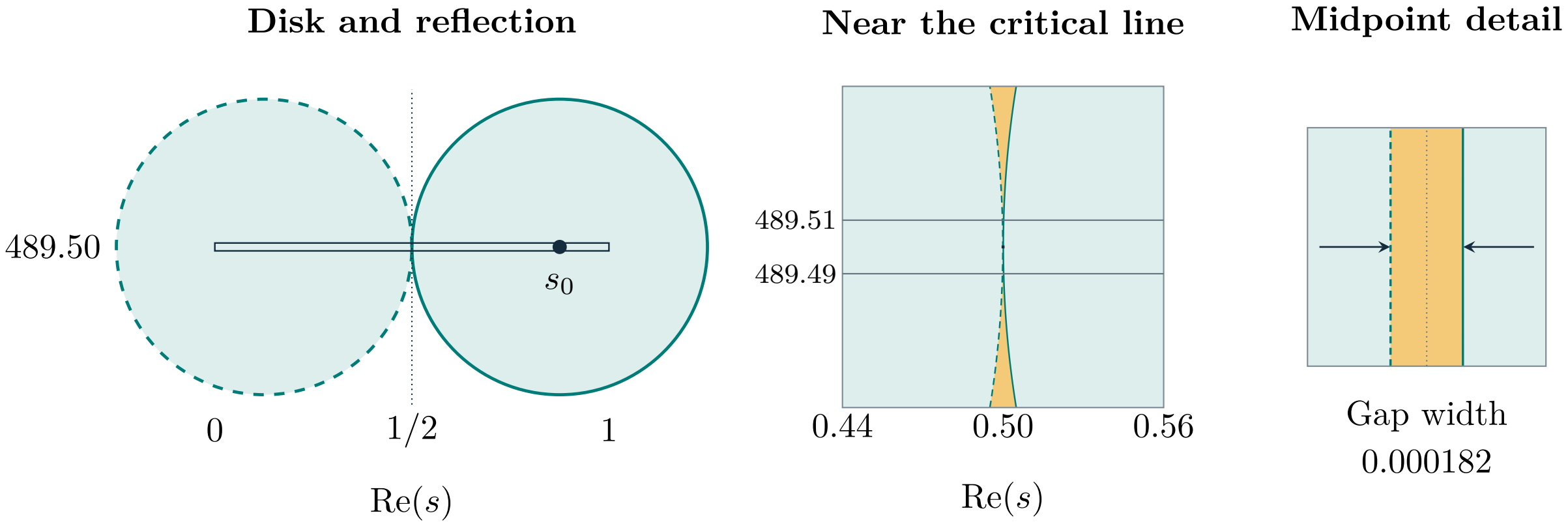

The same grid supplies an example. Take $j=489$, so that $s_0=7/8+489.5i$ and $\Lcert_{16}(s_0)\approx0.374909011444$. Figure~\ref{fig:short-disk} uses the slightly smaller radius $\ell=0.374909$. At the midpoint each disk stops $0.375-0.374909=0.000091$ from the critical line. Take $I=[489.49,489.51]$ and $\varepsilon=0.0003$. The farthest corner of the region to be excluded is at distance $\sqrt{0.3747^2+0.01^2}<\ell$. Thus any zero in this interval must lie strictly within $0.0003$ of the line. A separate count would be needed to prove that a zero is present.

\paragraph{Counting the zeros left unresolved.}
In the full square in Figure~\ref{fig:counting-cells}, all remaining zeros must lie in the two gold regions. One contour counts them both. Write $Q=Q(I)$ and traverse its boundary $\partial Q$ once counterclockwise. When $F$ has no zero on the boundary, the argument principle gives
\[
 k=\sum_{\substack{\rho\in\operatorname{int}Q\\ F(\rho)=0}}\operatorname{mult}_{\rho}(F)
  =\frac{1}{2\pi i}\oint_{\partial Q}\frac{F'(s)}{F(s)}\,ds
  =\frac{1}{2\pi}\Delta_{\partial Q}\arg F .
\]
Here the argument is the angle of $F(s)$ measured from the positive real axis. A continuous choice of that angle gains $2\pi$ on each net counterclockwise turn about the origin. Since $F$ is entire, $k$ counts its interior zeros with multiplicity.

To compute the angle change, start with the four edges. For each oriented segment $[p,q]$ we need a box in the complex \emph{value plane} containing \emph{every} value $F(p+u(q-p))$, $0\le u\le1$. In the primary run through height $1000$, we already have the Taylor coefficients $F_j=F^{(j)}(s_0)/j!$, $0\le j\le64$, from the disk calculation. Evaluate $P_{64}(w)=\sum_{j=0}^{64}F_jw^j$ by interval arithmetic on the box of offsets $w=s-s_0$ along $[p,q]$. Every point of the unit square satisfies $|w|\le b=9/8$. A bound $M_4^{\rm raw}$ for $|F|$ on $|s-s_0|=4$ gives, by Cauchy's estimate,
\[
 |F(s_0+w)-P_{64}(w)|
 \le M_4^{\rm raw}\sum_{j=65}^{\infty}(b/4)^j
 = M_4^{\rm raw}\frac{(b/4)^{65}}{1-b/4}.
\]
Enlarging the real and imaginary intervals by this amount on each end encloses $F$ along the entire segment. In each interval operation, outward rounding rounds the lower endpoint down and the upper endpoint up so that the interval contains the exact result.

If, for example, the box lies in the open upper half-plane, then every image value is nonzero and its angle can be followed in $(0,\pi)$. Any of the four open coordinate half-planes serves equally well. The angle change along the segment then equals $\operatorname{Arg}(F(q)/F(p))$, where $\operatorname{Arg}$ chooses the principal angle in $(-\pi,\pi]$. If the box fails the half-plane test, or the endpoint evaluations do not certify an angle strictly between $-\pi$ and $\pi$, bisect that segment and test its two halves. Let $n_{\partial}$ be the final number of accepted segments and $z_0,\ldots,z_{n_{\partial}}=z_0$ their successive endpoints. Choose any starting angle $\theta_0$ for $F(z_0)$ and add the certified increments in order:
\[
 \theta_{j+1}=\theta_j+\operatorname{Arg}\!\left(\frac{F(z_{j+1})}{F(z_j)}\right),
 \qquad
 k=\frac{\theta_{n_{\partial}}-\theta_0}{2\pi}.
\]
On each accepted segment a continuous angle stays in an interval of width $\pi$, so the principal angle of the quotient gives its full signed change. For example, from $179^\circ$ to $-179^\circ$ through the left half-plane the increment is $+2^\circ$. The accumulated angle may pass through $\pi$ or $2\pi$ without resetting. We enclose the sum of the increments divided by $2\pi$ and accept the unique integer it contains.

\paragraph{Work required for one count.}
Starting with four edges, each bisection replaces one segment by two. If $n_{\partial}$ segments are accepted, exactly $2n_{\partial}-4$ segments were tested. Once Taylor coefficients through degree $p$ are available, Horner evaluation of a segment enclosure uses $O(p)$ interval arithmetic operations. Thus the polynomial work is $O(pn_{\partial})$, with $O(n_{\partial})$ further endpoint evaluations of $F$ and angle computations. Their cost depends on the height and working precision.

The adaptive run determines $n_{\partial}$ as it goes. If bounds $\eta\le\min_{\partial Q}|F|$ and $M_1\ge\max_{\partial Q}|F'|$ with $\eta,M_1>0$ are known beforehand, one can instead prescribe a sufficient mesh. On a segment of length $h\le\eta/(4M_1)$ starting at $z$, every value of $F$ is within $\eta/4$ of $F(z)$. At least one coordinate of $F(z)$ has magnitude at least $\eta/\sqrt2$. Its sign therefore persists along the segment and can be certified from this disk with sufficient precision. This gives a mesh of $O(1+\operatorname{length}(\partial Q)M_1/\eta)$ segments. Obtaining $\eta$ is itself part of the difficulty when a zero lies close to an edge.

\paragraph{Which of the counted zeros lie on the critical line?}
Choose heights $t-h=v_0<\cdots<v_n=t+h$ at which Hardy's $Z$ in
\eqref{eq:hardy-Z} has certified nonzero signs, and let
\[
 S=\#\{j:0\le j<n,\ Z(v_j)Z(v_{j+1})<0\}.
\]
Each sign change brackets a zero in a different open interval. Hence $S\le k$. If $S=k$, the $k$ distinct critical-line zeros already exhaust the count with multiplicity. Each is simple, and there are no other zeros in the rectangle. In the special case $k=1$, reflection alone forces that one simple zero onto the critical line.

\paragraph{Verification through height $1000$.}
For $Q([111,112])$ in Figure~\ref{fig:counting-cells}, the four edges gave $n_{\partial}=25$ accepted segments, hence $46$ segment tests at degree $64$. The enclosed angle sum divided by $2\pi$ lies in $[2-2\cdot10^{-56},\,2+2\cdot10^{-56}]$, so $k=2$. The signs of $Z$ at $111$, $111.5$, and $112$ are $+,-,+$. Each gold gap therefore contains one simple critical-line zero. In the next square, centered at $7/8+112.5i$, the certified radius exceeds $0.6453>5/8$, and the disks clear the whole square.

This range is contained in the verification of Platt and Trudgian
\cite[Theorem~1]{platt-trudgian}. It serves here to illustrate how much
of each square the distance disks clear before a contour count is needed.
Their use of Turing's method establishes completeness up to a height.
Our contour count supplies the multiplicity count in each unresolved square.

At $m=16$ the disks cleared $312$ of the $1000$ squares. Of the remaining
$688$, contours counted $81$ empty squares, $565$ with one zero, and $42$
with two. Sign changes of $Z$ accounted for all $565+2\cdot42=649$ zeros,
proving simplicity in every occupied square. Every boundary was checked
for nonvanishing. A zero on a horizontal edge would require moving the
edge and retesting the adjoining squares.

The complete run took $3.1$ seconds of elapsed time for all $1000$ squares
together, using eight single-threaded processes on an AMD EPYC 9V74 at
$192$ bits. The $688$ contours required $17\,354$ accepted segments and
$31\,956$ segment tests including bisections. A repeat at degree $80$ and
$256$ bits reproduced every cell count.

\begin{figure}[!tb]
\centering
\includegraphics[width=0.67\linewidth]{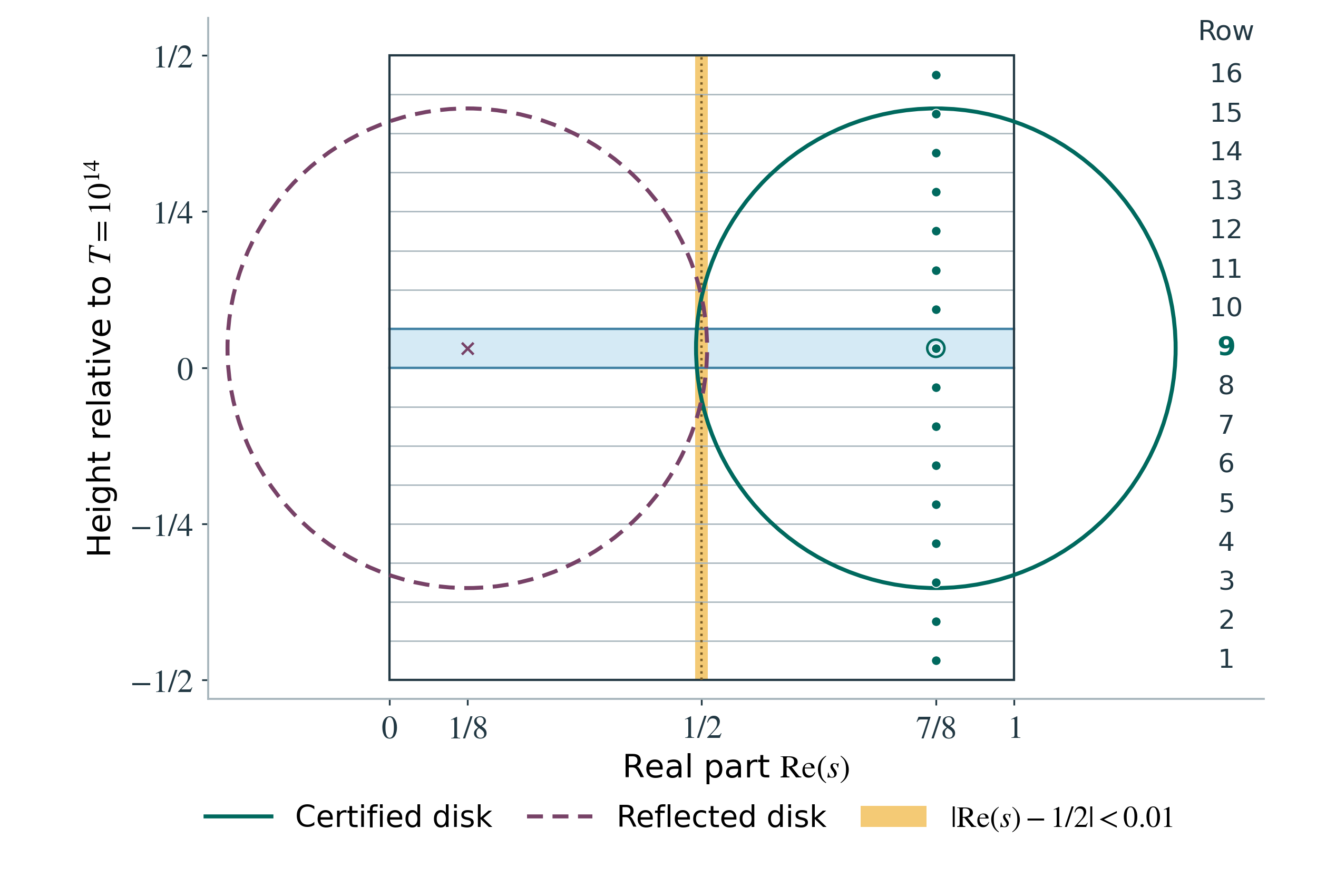}
\caption{The sixteen rectangles in the window centered at $10^{14}$.
Each dot on $\Re(s)=7/8$ is the center of a distance calculation.
For row~9, the solid circle is the certified disk boundary at
$s_9=7/8+i(T+1/32)$ and the dashed circle is its reflection.
The two disks cover the entire highlighted row. The same test is
applied in every row. All sixteen pairs exclude zeros outside the
gold band within their respective rows.}
\label{fig:sixteen-cells}
\end{figure}

\paragraph{Two windows at large heights.}
We applied the same tests to $[H,H+1]$, starting at the verification endpoint $H=3\,000\,175\,332\,800$ of Platt and Trudgian \cite[Theorem~1]{platt-trudgian}, and to $[T-1/2,T+1/2]$, centered at $T=10^{14}$. A single contour around either square gives the total number of zeros. To determine \emph{where the disks alone exclude zeros}, we split each height interval $[A,A+1]$ into sixteen equal parts. Row $j$ in Figure~\ref{fig:sixteen-cells} is the full-width rectangle $Q(I_j)$ with
\[
 I_j=[A+(j-1)/16,\,A+j/16],\qquad
 s_j=\tfrac78+i\bigl(A+(2j-1)/32\bigr),\qquad 1\le j\le16 .
\]
Its half-height is $1/32$. Clearing it by the disk at $s_j$ and its reflection requires only the corner test $\ell>\sqrt{(3/8)^2+(1/32)^2}=\sqrt{145}/32$, compared with $5/8$ for the unit square. For example, row~9 in the window centered at $T=10^{14}$ has certified
radius $\ell=0.383849515068$ at $m=32$, which exceeds $\sqrt{145}/32$.
Figure~\ref{fig:sixteen-cells} draws this disk and its reflection.
The choice of sixteen is an experimental grid size. A weaker test asks whether every possible zero is within horizontal distance $\varepsilon=0.01$ of the critical line. For a row it suffices that $\ell>\sqrt{(3/8-0.01)^2+(1/32)^2}$, even if the disk leaves the central band partly uncovered.

\begin{table}[!htbp]
\centering\small
\caption{Disk and contour tests in the two high windows. Each entry in the four middle columns counts rectangles. The elapsed time is for the primary run over the whole window.}
\label{tab:window-certificates}
\begin{tabular}{@{}lccccc@{}}
\toprule
& Empty by & \multicolumn{2}{c}{Remaining, by contour} & Confined by & Elapsed\\
\cmidrule(lr){3-4}
Height interval & disks & Empty & One zero & disks & time\\
\midrule
$[H,H+1]$ & $8$ & $4$ & $4$ & $16/16$ & $10.6$ s\\
$[T-1/2,T+1/2]$ & $6$ & $6$ & $4$ & $16/16$ & $60.2$ s\\
\bottomrule
\end{tabular}
\end{table}

In the $T$ window, disks cleared rows $1,2,8,9,15,16$. Contours cleared six more and gave one zero in each of rows $3,6,11,14$ (Table~\ref{tab:window-certificates}). In each window a separate check counted all sixteen contours and the whole square, giving four by either route. Four disjoint sign changes of $Z$ established simplicity and critical-line location. Disks alone established confinement at $\varepsilon=0.01$ in every row of both windows.

For each timed window, eight workers evaluated $128$ samples on one circle at $160$ bits, raising the precision for samples with fewer than $91$ bits of relative accuracy. These samples enclosed the Taylor coefficients through degree $127$. The program translated the expansion to each row center at $256$ bits and tried $m=16,32,64,96$ in order, stopping if disks cleared the row. The times in Table~\ref{tab:window-certificates} include sampling, disk tests and the remaining contours. The all-contour control, whole-square check and separate Hardy sign checks were outside these timings.
For the unit-height window centered at $10^{14}$, a separate FLINT
calculation using Turing's method and critical-line sign changes
confirmed in $56.4$ seconds that all four zeros were simple and on
the critical line.

With $\varepsilon=0.01$ fixed in advance, we also drew twelve independent integer starts uniformly from $0,\ldots,H-1$ and retained every draw. Disks certified confinement in $184$ of $192$ rows and throughout eight windows. Rechecking the same radii afterward at $\varepsilon=0.015$ gave full coverage in all twelve.

\paragraph{Verification without locating or counting zeros.}
The remaining rectangles can also be treated by the classical
Noshiro--Warschawski univalence criterion
\cite[Theorem~1.1]{pascu}. We give the short argument because it
explains precisely what a derivative enclosure certifies.

\begin{proposition}[A derivative test for a symmetric rectangle]\label{prop:derivative-rectangle}
Let $Q$ be a closed rectangle in $0\le\Re(s)\le1$, symmetric about the
critical line. If $F'(Q)$ lies in one open half-plane bounded by a line
through the origin, $Q$ contains at most one zero of $F$. If present,
that zero is simple and lies on the critical line.
\end{proposition}
\begin{proof}
For distinct $z,w\in Q$, convexity puts the segment between them in
$Q$. Hence
\[
 \frac{F(z)-F(w)}{z-w}=\int_0^1 F'\bigl(w+u(z-w)\bigr)\,du .
\]
After a fixed rotation, the integrand has positive real part everywhere.
Its integral is nonzero, so $F$ is injective on $Q$. Moreover $F'$ has
no zero there. A zero $\rho$ off the line would have a distinct reflected
zero $1-\overline\rho$ in $Q$, contrary to injectivity.
\end{proof}

To apply the test on a box, it suffices to certify a strict sign for either component of $F'$ throughout it. If $P_p(w)$ is the Taylor polynomial of $F(c+w)$, $|F|\le M_R^{\rm raw}$ on $|s-c|=R$, and $|w|\le uR$ with $0<u<1$, then Cauchy's coefficient estimate gives
\[
 |F'(c+w)-P_p'(w)|\le\frac{M_R^{\rm raw}}{R}
      \sum_{j=p+1}^{\infty}j u^{j-1}
 \le\frac{M_R^{\rm raw}}{R}\frac{(p+1)u^p}{(1-u)^2}.
\]
We enlarge the enclosure of the polynomial derivative by this remainder. A successful test proves the stated property of every zero in the box, whether or not the box contains a zero.

In Figure~\ref{fig:sixteen-cells}, disks cleared six complete rows. In each of the other ten they confined any zero to $|\Re(s)-1/2|<0.01$. Subdivision in height and the derivative test certified the remaining bands in $24$ subrectangles altogether, using the same $128$ certified circle samples of $F$. The calculation at $320$ bits reproduced the result at $256$ bits. Thus every zero in this unit window at $10^{14}$ is simple and on the critical line. This verification used no zero ordinate, contour count, or sign of Hardy's $Z$.

Over $[0,1000]$ we started with the right half of each unit square and its reflection. A disk could clear a pair, or the derivative test could certify the rectangle spanning the pair. If both tests were inconclusive, we divided the right-hand cell into four and tested each with its reflection. At $m=16$, degree $64$, and $192$ bits, disks cleared $6494$ pairs and derivative enclosures certified $740$. The greatest subdivision depth was four. Degree $80$ at $256$ bits gave the same totals. These numbers count pairs of cells.

Near a simple critical-line zero, continuity puts $F'$ in one open half-plane on a sufficiently small symmetric rectangle. Away from zeros, small disks certify nonvanishing. Hence a compact window with only simple critical-line zeros admits a finite cover of these two kinds. The existence of a cover gives no bound on the cost of finding it. A multiple zero defeats both tests at that point, and fixed precision or a subdivision limit can also leave a cell unresolved. The contour calculation additionally supplies a count when one is required.

\section*{Reproducibility}
\begingroup\small
ChatGPT (OpenAI) generated the computational scripts and ran the
interval-arithmetic experiments reported in this article.
The source package includes scripts, figure sources, raw interval results,
CSV tables, validation logs, and pinned dependencies. Rerun instructions
are in \texttt{anc/README.txt}. Under \texttt{anc/}, the directories
\texttt{additional-heights/}, \texttt{one-percent/}, and \texttt{line-one/}
contain the Section~\ref{sec:experiments} checks, including earlier-index
upper bounds, and the corresponding checks at $10^{14}$.
The count-based verification through height $1000$ is in
\texttt{continuous-range/}, the high and random windows in
\texttt{window-bench/} and \texttt{random-windows/}, and both
derivative-test experiments in \texttt{without-counting/}.
All centers are exact inputs. Interval enclosures include numerical and
truncation errors. Table~\ref{tab:time} retains the original timings. The separate
three-method comparison is reproduced by \texttt{anc/compare\_disk.py}.

At $s_0=7/8+10i$, a separate implementation in high-precision
\texttt{mpmath} arithmetic gave
$L_{512}=4.118748867764641179379785\ldots$ using two different
sampling circles (radius $8$ with $2048$ points at $900$ bits and
radius $5$ with $1536$ points at $1300$ bits). Both calculations
identified residual degree $513$
as the maximizer. The reported tail estimate $0.11641685\ldots$ was
below the finite maximum $0.24057185\ldots$. This floating-point
check covered one center. A fresh run of the distributed interval
code at that center reproduced the stored enclosure endpoints at all
nine tested indices.

\section*{Acknowledgment}
The existence of a family of bounds on the zeros of analytic functions
and their asymptotic convergence for polynomials suggested a natural question.
How accurately could these bounds estimate
the distance from a given point to the nearest zero of the Riemann zeta
function? The long history of the zeta function in number theory gave this
question particular appeal. Discussions with ChatGPT (OpenAI) encouraged
the author to pursue it. The extensive literature on the numerical evaluation
of the zeta function and the availability of rigorous software, especially
the Arb and Acb libraries in FLINT, made the computations reported here
possible. The author gratefully acknowledges ChatGPT's assistance in
exploring the mathematics, developing the proofs, and refining the
exposition. The author also used Claude (Anthropic) for comments on an
earlier draft and for the separate high-precision check at $7/8+10i$
described above.
Responsibility for the mathematical statements,
computations, and final presentation rests with the author.

\par\endgroup

\end{document}